\documentclass[12pt]{amsart}

\usepackage{amsfonts, amstext, amsmath, amsthm, amscd, amssymb, enumitem, url}
\usepackage{tikz-cd}
\usepackage{xcolor}
\usepackage{svg}
\usepackage{pdfpages}
\usepackage{pdflscape}
\usepackage[normalem]{ulem}

\usepackage[T1]{fontenc}

\usepackage[parfill]{parskip}
\usepackage{microtype}

\usepackage[colorlinks,citecolor=cyan,linkcolor=magenta]{hyperref}
\usepackage{multirow}
\usepackage{subfig}

\usepackage[nameinlink]{cleveref}

\usepackage{tikz}
\usetikzlibrary{arrows.meta}

\newtheorem{theorem}{Theorem}[section]
\newtheorem{definition}[theorem]{Definition}
\newtheorem{lemma}[theorem]{Lemma}
\newtheorem{proposition}[theorem]{Proposition}
\newtheorem{corollary}[theorem]{Corollary}

\newtheorem*{NoNumberThm}{Theorem}

\theoremstyle{remark}
\newtheorem{remark}[theorem]{Remark}
\newtheorem{example}[theorem]{Example}

\newcommand{\Z}{\mathbb{Z}} 
\newcommand{\N}{\mathbb{N}}

\newcommand{\R}{\mathbb{R}}

\newcommand{\la}{\lambda}
\newcommand{\A}{\mathcal{A}}
\newcommand{\I}{\mathcal{I}}
\newcommand{\cH}{\mathcal{H}}
\newcommand{\cQ}{\mathcal{Q}}

\title{Ergodicity for $\mathbb Z^d-$covers of half-translation surfaces}

\author[Berk]{Przemysław Berk}
\address{Faculty of mathematics and computer science, Nicolaus Copernicus University, ul. Chopina 12/18, 87-100 Toru\'n, Poland}
\email{zimowy@mat.umk.pl}

\author[Lanneau]{Erwan Lanneau}
\address{UMR CNRS 5582, 
Univ. Grenoble Alpes, CNRS, Institut Fourier, F-38000 Grenoble, France}
\email{erwan.lanneau@univ-grenoble-alpes.fr}

\begin{document}

\date{\today}

\begin{abstract}
For any $d\geq 1$, we prove that the vertical measured foliation on a generic $\mathbb Z^d$-cover of a generic half-translation surface in a suitable stratum is ergodic (a stratum is {\em suitable} if the multiplicities of the singularities of the surface, taken modulo 4, is not of the form $(0,0,\dots,0)$ or $(1,3,0,0,\dots,0)$).

This extends the celebrated theorem of Masur and Veech on quadratic differentials  to the setting of infinite abelian covers of quadratic differentials in suitable strata.
\end{abstract}

\maketitle

\section{Introduction}

\subsection{Motivation and result}

The ergodic theory of translation flows, and more generally measured foliations, has a long and rich history, starting with the ground-breaking work by Masur~\cite{masur_interval_1982} and Veech~\cite{veech_gauss_1982} on the dynamics of translation flows on flat surfaces. Throughout this paper, unless explicitly stated otherwise, a flat surface means a translation surface $(X,\omega)$ where $X$ is a Riemann surface and $\omega$ is a non zero holomorphic form. We can naturally define a (vertical) translation flow $\phi_t$ on $X$. These surfaces are equipped with the Lebesgue area form $\mu=i/2\ \omega \wedge \overline{\omega}$ that is invariant under $\phi_t$. 
The fundamental result of Masur and Veech asserts that ergodicity of the vertical flow holds generically.
\begin{NoNumberThm}[Masur~\cite{masur_interval_1982}; Veech~\cite{veech_gauss_1982}]
For a generic compact translation surface $(X,\omega)$, the vertical translation flow $\phi_t$ on $X$ is uniquely ergodic (for the area form $\mu$).
\end{NoNumberThm}
A natural problem is to understand how these ergodic properties behave when one passes to infinite flat surfaces. While the theory is now very well understood in the compact case, it is much less developed in the infinite-measure setting. More importantly, before addressing ergodic questions, one has to find a suitable framework in which {\em genericity} can be discussed for non-compact flat surfaces. 

Infinite covers of compact flat surfaces constitute a particularly rich setting in which one can hope to establish general dynamical results. The main theorem of this paper is the following. It provides a counterpart to the classical theorem of Masur and Veech in the setting of infinite abelian covers. We have stated our theorem in a particular case for clarity. See~\Cref{thm: main} for a precise and more general statement. 

For half-translation surfaces (or for quadratic differentials) there is no flow, and this notion is instead replaced by that of a vertical measured foliation $\mathcal F$. The ergodicity of $\mathcal F$ is equivalent to the ergodicity of $\phi_t$ when this foliation is orientable. We will establish
\begin{NoNumberThm}
Let $k\geq 1$. For a generic compact connected half-translation surface $X$ with at least two poles, and for a generic connected  $\mathbb Z^k-$covering $X \times \mathbb Z^k$ of $X$, the lift of $\mathcal F$ to $X \times \mathbb Z^k$ is ergodic (with respect to the product of the Lebesgue measure $\mu$ on $X$ and the counting measure on $\mathbb Z^k$).
\end{NoNumberThm}
We can pass to a double cover that makes the foliation orientable, thus obtaining a translation surface $\widehat X$. Ergodicity of the flow $\phi_t$ on $\widehat X$ is equivalent to the ergodicity of the foliation $\mathcal F$ on $X$. This provides a framework for an analogous theorem for translation surfaces. This is the setting of~\Cref{thm: main} below.

\subsection{Terminology}
\label{sec:term}

\subsection*{Flat surfaces} A translation surface $(X,\omega)$ is a flat surface with conical singularities whose chart are translation $z \mapsto z + c$, allowing the definition of a vertical translation flow $\phi_t$, preserving the Lebesgue measure $\mu=i/2\ \omega \wedge \overline{\omega}$. When change of coordinates also allow half-turns ($z \mapsto \pm z + c$), this defines a half-translation surface, geometrically given by a quadratic differential $q$ on $X$. This differential induces two orthogonal transverse measured foliations (horizontal and vertical) that are non orientable. 

Passing to the canonical double cover $p : (\widehat X,\widehat \omega) \longrightarrow (X,q)$ we can lift these measured foliations to  orientable foliations on $\widehat X$. We thus have a translation surface, and a vertical translation flow on the double cover.

\subsection*{Moduli spaces and strata} 
Throughout this paper, $\cH_g$ will denote the moduli space of Abelian differentials $\omega$ on Riemann surfaces $X$ of genus $g\geq 1$. For any non-negative integer partition $(\kappa_1, \kappa_2, \ldots, \kappa_s)$ of $2g-2$ we will denote by $\cH(\kappa_1, \dots, \kappa_s)\subset \cH_g$ the stratum of translation surfaces having $s$ labeled zeros of orders $\kappa_1, \ldots, \kappa_s$. 
Each such stratum carries a natural Lebesgue measure, which is finite when restricted to the locus of surfaces of area one $\cH^{(1)}(\kappa_1, \dots, \kappa_s)$. We will refer to this measure as the Masur--Veech measure.

Similarly, we denote by $\cQ_g$ the moduli space of holomorphic quadratic differentials $q$ on Riemann surfaces of genus $g$. For any integer partition $(\kappa_1, \ldots, \kappa_s)$ of $4g-4$ with $\kappa_i \geq -1$, the space $\cQ_g$ is decomposed into strata $\cQ(\kappa_1, \ldots, \kappa_s)$ of half-translation surfaces with prescribed zeros and simple poles. As for the case of Abelian differentials, each  stratum is equipped with a canonical local Lebesgue measure that restricts to a finite measure on the corresponding unit-area hypersurface.

\subsection*{Suitable strata}
We will prove our theorem for certain subfamilies of strata, which we will call ``suitable strata'' throughout this paper. A stratum is called {\em suitable} if it is {\em not} of the form
\begin{enumerate}
\item $\cQ(\kappa_1, \ldots, \kappa_s)$ where for all $i$, $\kappa_i \equiv 0 \mod 4$, or
\item $\cQ(4k+1,4k'+3, \kappa_1, \ldots, \kappa_s)$ where for all $i$, $\kappa_i \equiv 0 \mod 4$ and $k,k'\in \mathbb Z_{\geq 0}$.
\end{enumerate}

\subsection*{Abelian covers} 
Given the canonical double cover $p : (\widehat X,\widehat \omega) \longrightarrow (X,q)$, we denote the associated involution on $\widehat X$ by $\mathfrak I$.  Let $k\in \N_{>0}$ and $J_1,\ldots, J_k\subset \widehat X$ be $k$ intervals, all transverse to the vertical flow $\phi$ on $\widehat{X}$. Consider also $k$ intervals $J_1',\ldots, J_k'\subset \widehat X$, where $J_j'=\mathfrak I(J_j)$. Let $G$ be an infinite abelian group generated by $k$ elements $g_1,\ldots,g_k$. We construct the abelian cover $\widehat X\times G$ of $\widehat X$ in the following way: for every $g\in G$ on $\widehat X\times\{g\}$, 
we glue via translation the interval $J_j\times\{g\}$ to the interval $J_j\times\{g+g_j\}$ and the interval $J_j'\times\{g\}$ to the interval $J_j'\times\{g-g_j\}$. With such identifications, $\mathcal X:=\widehat X\times G$ is an infinite translation surface and thus we may consider a vertical translation flow $\Phi=(\Phi_t)_{t\in\R}$ on $\mathcal X$. See~\Cref{sec: oddfunctions} for more details and~\Cref{fig:GIET:covering} for an explicit non-trivial example.

An alternative definition is the following observation. The slits $J_i,J'_i$ can be viewed as elements in $H_1(\widehat{X},\Sigma,\mathbb Z)$ where $\Sigma$ is the set of endpoints of the slits. Then the covering $\mathcal X$ is precisely the covering induced by the dual of the element $\gamma = \sum_{i=1}^k J_i - J'_i \in H_1(\widehat{X},\Sigma,\mathbb Z)$. Observe that $\Phi$ is virtually recurrent, since by construction, one has $\int_\gamma \widehat \omega = 0$ (see~\cite{fraczek_non-ergodic_2014} for more details).

\subsection*{Generic abelian covers} 
We consider a random choice of $k\ge 1$ intervals on $\widehat{X}$. It means that the admissible set of endpoints comes from a full Lebesgue measure set in $(\widehat X)^2$. Note that two points on a surface may be usually connected by infinitely many geodesic segments.  However, our result depends only on the endpoints, as long as the direction of the connecting segment is transversal to the direction of $\phi$. We extend this notion of typicality of the interval to $k$ intervals, by considering product space $(\widehat X)^{2k}$, with the product Lebesgue measure~$\hat \mu$.

We then take any discrete abelian group $G$ of $k$ generators, and to each of the slits we assign one of them. Then we lift the whole picture to $\widehat X$ with $k$ pairs of slits such that inside each pair, one of the intervals has a generator of $G$ assigned, while the other is assigned to the inverse of the same generator. We consider each of these intervals as a slit and we take an infinite $G$-cover of $\widehat X$ with the principle of gluing between them given by the generators assigned to each of the slits.

Alternatively we could consider the choice of endpoints on $X$ and then lift it to $\widehat X$. Indeed, this follows from the fact that for a generic choice of intervals, for every $1\le j\le k$, we have $p(J_j)=p(J_j')$ and the endpoints of one of these intervals determine the endpoints of the other.

The main theorem we will prove is
\begin{theorem}\label{thm: main}
Let $k\in\N_{>0}$ and $G$ be a discrete abelian group with $k$ generators. Let $\cQ(\underline{\kappa})$ be a suitable stratum of quadratic differentials. Then, for a typical half-translation surface (for the Masur--Veech measure) $(X,q)\in \cQ(\underline{\kappa})$, for a typical choice of intervals $J_1,\ldots,J_k \subset X$, the vertical flow $(\Phi_t)_{t\in\R}$ on the infinite translation surface $\widehat X\times G$, where $\widehat X$ is the double orientating cover of $X$, is ergodic with respect to $\widehat \mu\otimes \rho$ where $\rho$ is the counting (Haar) measure on $G$.
\end{theorem}
\begin{remark}
To the best of our knowledge, this is the first result of its kind shown to hold for a typical family of surfaces, with typicality referring to both the covered surface and the chosen slits. We prove this result by combining some well known facts and results with new remarks and methods concerning the combinatorics of the surfaces as well as the control of the transformations obtained as first return maps of the translation flow to the union of properly chosen infinitely many intervals. This approach is inspired by the results of the first author and Trujillo from \cite{berk_ergodicity_2024}, where the authors prove ergodicity of $\mathbb Z$-extensions of symmetric interval exchange transformations on $[0,1)$ by the function $2\chi_{(0,1/2)}-1$ as the result proven there can be seen a special case of the Theorem \ref{thm: main}.
\end{remark}

\begin{remark}
Kerckhoff, Masur, and Smillie~\cite{KMS} famously generalized Masur--Veech result to all compact flat surfaces and Lebesgue almost every directions. One might naturally wonder whether KMS theorem can be generalized to this framework. In contrast with the finite-genus setting, infinite translation surfaces often exhibit new dynamical phenomena, and ergodicity is no longer expected to hold generically. A particularly important family of examples arises from $\mathbb Z^d$-covers of compact flat surfaces. In this context, Frączek and Ulcigrai~\cite{fraczek_non-ergodic_2014} obtained groundbreaking results on the periodic wind-tree model, proving the {\em non-ergodicity} of the directional flow on a large class of infinite covers. 
\begin{NoNumberThm}[Frączek--Ulcigrai~\cite{fraczek_non-ergodic_2014} (Theorem 7.1)]
For a typical compact translation surface $(X,\omega)$, for any $\Z$ cover of $(X,\omega)$ given by two intervals $J,J'$ as described above, for almost every $\theta\in \mathbb S^1$, the translation flow $\widehat \phi^\theta_t$ in direction $\theta$ on $\widehat X$ is not ergodic for the measure $\widehat \mu\otimes \rho$.
\end{NoNumberThm}
In contrast, our~\Cref{thm: main} applies to the strata $\cH(2)$ or, more generally, to the hyperelliptic connected components $\cH^{\mathrm{hyp}}(2g-2)$ and $\cH^{\mathrm{hyp}}(g-1,g-1)$ for a typical $(X,\omega)$ and a typical $\Z$ cover given by $J$ and $J'=\tau(J)$ where $\tau$ is the hyperelliptic involution.

\end{remark}

\subsection{Context}
Although the picture in the case $\mu(M)<\infty$ is relatively clear, we know much less about the situation when $\mu(M)=\infty$. Firstly, it was proven by Arnoux, Ornstein, and Weiss \cite{arnoux_echanges_1981} that \text{every} aperiodic measure-preserving automorphism is measurably isomorphic to an interval exchange transformation, with possibly infinitely many intervals of continuity. This shows that talking about a \emph{generic} interval exchange transformation of infinite number of intervals (and these are what we get if we consider transversal sections for infinite measure-preserving translation flows), has little to no point in general. Still, even after restricting to natural, well parametrized subfamilies of infinite translation surfaces, there are not many results on ergodicity of translation flows.

In the presentation of known results on the ergodicity of infinite translation flows, we mostly follow the recent excellent book on infinite translation surfaces by Delecroix, Hubert and Valdez \cite{delecroix_hubert_valdez}.  The first family of well studied infinite translation surfaces are the \emph{infinite staircases}. It is a surface obtained by considering infinite covers of a torus $\mathbb C/\mathbb Z^2$ which has a very rich affine group. In this case, it follows by the work of Oren \cite{oren_ergodicity_1983}, that a translation flow is ergodic if and only if its direction is irrational. More extensive study, including other dynamical properties of the infinite staircase, was done by Aaronson, Nakada, Sarig and Solomyak in \cite{aaronson_invariant_2002}.  

The next classical family is the \emph{Ehrenfest tree model}, a billiard flow on the plane with periodic rectangular obstacles. It was proven by Frączek and Ulcigrai in \cite{fraczek_ergodic_2012}, that a typical direction in this model is not ergodic. However, Hooper in \cite{hooper_ehrenfest_2015} showed that there are uncountably many ergodic directions as well. 

A closely related to the above model is a family of covers of a half-translation surface with a \emph{slit}, that is a cut in the surface through which it is glued to identical copies of itself so that the resulting object is a translation surface. The ergodicity of translation flows in this regime was studied by Panov (and thus are often called \emph{Panov surfaces}). Moreover, when the obtained surface becomes a cover of a torus with a slit, was studied more extensively, since it models a physical object called \emph{Eaton lens system}. It was proven by Frączek, Shi, and Ulcigrai in \cite{fraczek_genericity_2018} that for a typical direction of a light ray in the Eaton lens system, it stays trapped. In particular, this means that the associated translation flow is not ergodic.

For further related work, see~\cite{argentieri_ergodicity_2024} regarding ergodicity for typical skew product over typical IET, see~\cite{Pollicott,Tumarkin} regarding the lifts of the stable foliations of a pseudo-Anosov map. There are also examples of Conze and Hooper--Hubert--Weiss for particular abelian covers of Veech surfaces~\cite{delecroix_hubert_valdez}. See also~\cite{Fougeron2026} for a Rauzy–Veech-type renormalization for interval exchange transformations on infinitely many intervals.

\subsection{Outline of the paper} The paper is organized as follows. In~\Cref{sec:preliminaries} we recall the main objects and facts used, in particular those concerning skew products, interval exchange transformations, flat surfaces and Rauzy induction. We also include there the construction of the double covering of half-translation surfaces, on which we study the ergodicity of translation flow. In~\Cref{sec:suitable} we introduce the combinatorial data required for the main result to hold, as well as identify the strata of moduli space of quadratic differentials to which these data correspond. In~\Cref{sec: oddfunctions} we show how the study of ergodicity of the flow on infinite abelian covering of a surface boils down to studying skew products over interval exchange transformations, with cocycles exhibiting certain symmetries. In~\Cref{sec:towers}, we describe the picture obtained by returning to a proper subset via the Rauzy induction. It allows to point out the data required to apply the criterion for ergodicity of skew products. Finally, in~\Cref{sec:proof}, we finish the proof of~\Cref{thm: main} by combining information from previous sections and showing that the group of essential values (as defined in~\Cref{sec:skew}) is the full group of the covering.

\subsection*{AI Statement}
The authors declare that no generative artificial intelligence tools were used at any stage of the mathematical research or in the writing of this manuscript.

\subsection*{Acknowledgments} 
The authors thank Krzysztof Frączek for helpful conversations during the elaboration of this project. The first author was supported by the National Science Center (Poland) NCN OPUS Grant
No. 2025/57/B/ST1/00704. The second author was supported by the French National Research Agency (ANR) through the project SUGAR (ANR-25-CE40-0416).

\section{Preliminaries}\label{sec:preliminaries}

We review useful results concerning interval exchange transformations, Rauzy induction and essential values. For a general introduction to translation surfaces and their moduli spaces, we refer the reader to the surveys~\cite{masur_chapter_2002,delecroix_hubert_valdez}, or any of the many other surveys listed in~\cite{delecroix_hubert_valdez}. For the theory of coverings and cocycles, see~\cite{aaronson_introduction_1997,aaronson_invariant_2002}.

\subsection{Skew products}
\label{sec:skew}
Let $(X,\mathcal B,\mu)$ be a probability Borel measure space and let $T$ be a $\mu$-measure preserving automorphism of $X$. Moreover, consider a discrete abelian group $G$ considered with a Haar (counting) measure $\rho$ and metric $d$ and let $f:X\to G$ be a measurable map. A \emph{skew product} $T_f$ is an automorphism of a space $(X\times G,\mu\otimes \rho)$ given by the formula 
\[
T_f(x,g):=(T(x),g+f(x)).
\]
Note that if $\rho$ is an infinite measure, then so is $\mu\otimes \rho$. We refer to $T$ as the \emph{base} of $T_f$ and to $f$ as its \emph{cocycle}.

The study of ergodicity of flows considered in this article boils down to studying ergodicity of $T_f$. It is in general not an easy task to investigate ergodicity of infinite measure preserving transformations. However, in case of skew products there is a classical tool called essential values, which we are going to use. Namely, we say that $a\in G$ is an \emph{essential value} of $T_f$ if for every set of $\mu$-positive measure $A\subset X$, there exists $n\in\Z$ such that 
\[
\mu\{ x\in X\mid x,T^n(x)\in A\ \text{and}\ S_{n}(f)(x)=a \},
\]
where 
\[
S_n(f)(x):=\begin{cases}
    \sum_{i=0}^{n-1}f(T^i(x))&\text{ if }n>0,\\
    0 &\text{ if }n=0,\\
    -\sum_{i=n}^{-1}f(T^i(x))&\text{ if }n<0,
\end{cases}
\]
is the $n$-th \emph{Birkhoff sum} of $f$ in $x\in X$. We denote by $Ess(T_f)$ the set of all essential values of $T_f$. We have the following classical criterion for ergodicity of skew products (see Paragraph 8.2 in \cite{aaronson_introduction_1997}). 
\begin{theorem}\label{thm: essval}
    The set $Ess(T_f)$ is a closed subgroup of $G$. Moreover, if $Ess(T_f)=G$, then the skew product $T_f$ is ergodic with respect to $\mu\otimes\rho$.
\end{theorem}
\begin{remark}\label{rmk: generators enough}
    Note that in view of Theorem \ref{thm: essval}, to get ergodicity of $T_f$, it is enough to prove that $g_1,\ldots,g_k\in Ess(T_f)$, with $\langle g_1,\ldots,g_k\rangle=G$.
\end{remark}
For our purposes we will use modified version of the criterion for ergodicity of skew products. This is the notion of {\em rigidity sets} below.
\begin{definition}
\label{def:rigidity}
An increasing sequence of	natural numbers $(q_n)_{n \in \N}$ is called a 
	\emph{partial rigidity sequence} if there exists a sequence of measurable subsets $(\Xi_n)_{n \in \N}$ of $X$ , called \emph{rigidity sets}, and 
	$\delta>0$ such that: 
\begin{enumerate}
	\item[(i)] \label{cond:towers_measure} $\mu(\Xi_n) \to \delta > 0,$ 
	\item[(ii)] \label{cond:quasi_invariance} $\mu(\Xi_n \Delta T(\Xi_n)) \to 0$, 
	\item[(iii)] \label{cond:partial_rigidity} $\sup_{x \in \Xi_n} d(x, T^{q_n}x) \to 
	0$.
\end{enumerate}
In this case, we say that $(q_n)_{n \in \N}$ is a sequence of 
\emph{$\delta$-partial rigidity sets} along the sequence $(\Xi_n)_{n \in \N}$ of 
rigidity times. 
\end{definition}
We have the following sufficient condition for an element to be in $Ess(T_f)$.
\begin{proposition}[Corollary 2.8 
	in \cite{conze_cocycles_2011}]
	\label{prop:intessentialvalue}
	Let $f: X \to G$ 
	be a $G$-valued cocycle in $L^1(X, \mu)$ with zero mean. Suppose there 
	exist partial rigidity times $(q_n)_{n \in \N}$ and corresponding rigidity 
	sets $(\Xi_n)_{n \in \N}$  such that $S_{q_n}(f)|_{\Xi_n}=a$, for some 
	$a\in G$. Then $a \in Ess(T_f)$. 
\end{proposition}

In the proof of~\Cref{thm: main}, we use Proposition \ref{prop:intessentialvalue} to show that some set of generators of $G$ is included in the subgroup of essential values, which by Remark \ref{rmk: generators enough}, is enough to deduce ergodicity. The main tool we used in this paper, for constructing Rokhlin towers $(\Xi_n)_{n \in \N}$, is the Rauzy--Veech induction: see~\Cref{sec:Rauzy:Rokhlin}.

\subsection{Interval exchange  transformations}

We recall the connection between IETs and linear involutions, as well as the consequences of Birkhoff sums on a lifted linear involutions. Rather than recalling all the technical definitions and details, we present only the material necessary for this paper; we refer the reader to~\cite{YoccozPisa,boissy_dynamics_2009} for a full exposition.

\subsubsection{Classical interval exchange  transformations}

An \emph{interval exchange  transformation (IET)} $T$ defined on a union of bounded intervals $\widehat I$ is a bijection on $\widehat I$ that 
is a piecewise translation.
When the intervals of $\widehat I$ are ordered,  such a transformation is completely determined by three pieces of data: the exchanged subintervals $\{\widehat I_\alpha\}_{\alpha \in \A}$ labelled by a finite 
alphabet $\mathcal A$, their lengths $\lambda \in \R_+^\A$, and a permutation $\pi$ encoding their images before and after the transformation. 

Throughout this work, we will most of the time consider the situation where $\widehat I=I\cup I'$ is a disjoint union of two intervals of the same length $|I|=|I'|$. 

We will often simply use the notation $T=(\pi,\lambda)\in \mathcal C(\mathcal{A}) \times \R_+^\mathcal A$, where $\mathcal C(\mathcal{A})$ is the set of irreducible permutations on $\mathcal{A}$.

\subsubsection{Symmetric interval exchange transformations and odd functions}
Let $\widehat I=I\cup I'$ be a disjoint union of two intervals of length $|I|=|I'|$ . Let $\mathcal I:\widehat I\to \widehat I$ be an involution of $\widehat I$ such that $\mathcal I(I)=I'$ and whose derivative is everywhere $-1$. We say that a function $f:\widehat I\to \R^k$ is \emph{0-odd} if it satisfies
\begin{equation}\label{eq: def_0odd}
f(x)=-f\circ \I(x).
\end{equation}
Let now $T:\widehat I\to \widehat I$ be an interval exchange transformation. We say that $T$ is \emph{$\mathcal I$-symmetric} (or simply \emph{symmetric}) if it satisfies
\begin{equation}\label{eq: def_Isymmetric}
T^{-1}\circ \I=\I\circ T \text{ almost everywhere.}
\end{equation}
Finally, we say that the function $f:\widehat I\to \R^k$ is \emph{1-odd} if it satisfies
\begin{equation}\label{eq: def_1odd}
f(x)=-f(T^{-1}\circ \I(x))\text{ almost everywhere.}
\end{equation}
If $T$ is $\mathcal I$-symmetric, then a 1-odd function is simply a function which is ''odd'' on each exchanged interval, that is, its graph restricted to each of the exchanged interval, is center-symmetric w.r.t. the center of the corresponding interval. 

In this article, we will study the Birkhoff sums of 1-odd functions for the symmetric IETs. 
\begin{lemma}
\label{eq: oddBS}
If $T$ is symmetric and $f$ is 1-odd, then for every $n\in\N$, we have 
\begin{equation*}
S_{n}(f)(T^{-1}\circ\mathcal I(x))=-S_n(f)(T^{-n}(x))+f(T^{-n}(x))-f(x) 
\end{equation*}
\end{lemma}
\begin{proof}[Proof of~\Cref{eq: oddBS}]
For every $n\in\N$, we compute
\begin{equation*}
\begin{split}
S_{n}(f)(T^{-1}\circ\mathcal I(x))&=\sum_{i=0}^{n-1} f(T^{i}(T^{-1}\circ\mathcal I(x))=\sum_{i=0}^{n-1} f(T^{-1}\circ\mathcal I(T^{-i}x))\\
&=-\sum_{i=0}^{n-1} f(T^{-i}x)=-S_n(f)(T^{-n}(x))+f(T^{-n}(x))-f(x) 
\end{split}
\end{equation*}
    This ends the proof.
\end{proof}
The reason to consider the final expression above in such a form, follows from the fact that we will take $n$ to be a partial rigidity sequence and thus it allows for better comparison of the Birkhoff sums of the point and its images along the rigidity times.

\subsubsection{Linear involutions (see~\cite[Section 2]{boissy_dynamics_2009})}
Linear involutions are the analogues of IETs, but for non-orientable foliations. Let $I$ be an interval. We consider the involution $\iota$ on $I\times \{\pm 1\}$ defined $(x,\varepsilon)\mapsto (x,-\varepsilon)$. A linear involution on $I$ is a map $S:=\iota\circ \tilde{S}$ defined on $I\times \{\pm 1\}$, where $\tilde S$ satisfies the following conditions:
\begin{itemize}
\item $\tilde{S}$ is a smooth involution without fixed points, defined
  on  $(I\times\{\pm 1\})\backslash \Sigma$,
\item If $p=(x,\varepsilon)$ and $S(p)$ belong to the same interval in $I\times\{\pm 1\}$ then the derivative of $\tilde{S}$ at 
$p$ is $-1$, otherwise the derivative of $\tilde{S}$ at $p$ is $1$.
\end{itemize}
It generalizes the definition of IETs. Similarly, we can encode linear involutions by a partition given by the exchanged subintervals $\{I^{1}_\alpha,I^{2}_\alpha\}_{\alpha \in \A}$, a generalized permutation $\pi$ defined over a finite alphabet $\mathcal A$, and by the lengths of the maximal subintervals $\lambda\in \mathbb R_+^{\mathcal A}$ where $S$ is continuous (see~\cite[Definition 3.1]{boissy_dynamics_2009}). By construction, we have $\tilde S(I^{1}_\alpha) = I^{2}_\alpha$.

Formally, if $\mathcal A$ is an alphabet over $d$ letters, a \emph{generalized
permutation} of type $(m,2d-m)$, is a two-to-one map $\pi:\{1,\ldots,2d\}\rightarrow \mathcal{A}$. We will usually represent such generalized permutation by the table:
$$
\left(\begin{array}{ccc}
\pi(1) & \dots& \pi(m) \\
\pi(m+1) & \dots & \pi(2d)
\end{array}\right). 
$$
\begin{example}
\label{ex:GIET}
These maps come naturally as the double first return maps of the (unoriented) vertical foliation on a transversal in a half-translation surface. In~\Cref{fig:GIET:double}, the underlying generalized permutation $\pi$ (of type $(m,2d-m)=(5,5)$) associated to the linear involution is
$$
\pi=\left(\begin{array}{ccccc}
A & B& C & B & D \\
D & A & C & E & E
\end{array}\right). 
$$
\end{example}
We will often simply use the notation $S=(\pi,\lambda)\in \mathcal C(\mathcal{A}) \times F_{\pi}$, where $\mathcal C(\mathcal{A})$ is the set of irreducible generalized permutations on $\mathcal{A}$ and $F_{\pi} \subset \R_+^\mathcal A$ is the codimension one subspace given by the linear equation
$\sum_{j\le m}\la_{\pi(j)} = \sum_{j\geq m+1}\la_{\pi(j)}$ (see~\cite[Definition 3.1]{boissy_dynamics_2009}, although this notion will not be used in this paper). A letter $\alpha\in \mathcal A$ is {\em simple} if $x$ and $\tilde S(x)$ does not belong to the same interval in $I\times \{\pm 1\}$ for $x\in I^{1}_\alpha$ (or, equivalently  $I^{1}_\alpha$ and $I^{2}_\alpha$ does not belong to the same interval), otherwise, it is a {\em double} letter. In the previous example, the letters $\{B,E\}$ are double, while the letters $\{A,C,D\}$ are simple. Obviously, if all letters are simple then $S$ is a classical IET.

\subsubsection{Linear involutions and symmetric interval exchange transformations}
\label{sec:lift:involution}
A natural method for constructing symmetric IETs consists in lifting linear involutions. Given a linear involution $S=(\pi,\lambda)$, defined on $I\times \{\pm 1\}$, we consider $I'$ a copy of the interval $I$ obtained by a $180^\circ$ rotation. The associated involution is $\mathcal{I} : \widehat{I} \longrightarrow \widehat{I}$, where $\widehat{I} = I' \sqcup I$. It has derivative $-1$. We will construct a symmetric interval exchange transformation $T$, defined on the doubled alphabet $\widetilde{\mathcal A}=\{\alpha,\alpha':\alpha\in\mathcal A\}$, as follows.

For every letter $\alpha \in \mathcal{A}$, let $I^{1}_\alpha,\ I^{2}_\alpha \subset I$ be the associated intervals of continuity of the map $S$. If $\alpha$ is a double letter (namely $I^{2}_\alpha=\tilde S(I^{1}_\alpha)$ and $I^{1}_\alpha$ belong to the same connected component of $\widehat{I}$) we define a new labeling as $I_\alpha:=I^{1}_\alpha$ and $I_{\alpha'}:=I^{2}_\alpha$. We declare that the new transformation $T$ maps $I_\alpha$ to $\mathcal{I}(\tilde S(I^1_\alpha))$, and $I_{\alpha'}$ to $\mathcal{I}(\tilde S(I^2_\alpha))$, via translation. We extend $T$ to $\mathcal{I}(I_\alpha)$ and $\mathcal{I}(I_{\alpha'})$ accordingly (see~\Cref{ex:lift} below). Otherwise, $\alpha$ is a simple letter, we set $T(I_\alpha) = S(I_\alpha)$ and $T(\mathcal{I}(I_\alpha)) = \mathcal{I}(S(I_\alpha))$. And we proceed similarly for $I_{\alpha'}$.

\begin{figure}[htbp]
    \includegraphics[width=0.8\linewidth]{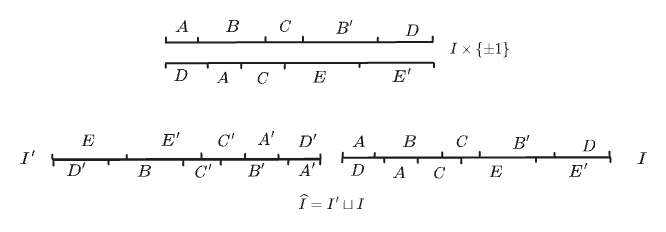}
\caption{
The lift of the linear involution with permutation in~\Cref{ex:GIET}. The associated lifted permutation is defined over the alphabet $\{A,A',B,B',C,C',D,D',E,E'\}$, and is given by
$\left(
\begin{smallmatrix}
E & E' & C' & A' & D' & | & A & B & C & B'  & D\\
D' & B & C' & B' & A' & | & D & A & C  & E & E'
\end{smallmatrix}
\right)
$.}
\label{ex:lift}
\end{figure}

\begin{definition}
\label{def:non-canonical}
We will say that the IET $T$ constructed above is a lift of $S$, and that the associated permutation $\widehat \pi$ is a lift of $\pi$. We will denote the data associated with $T$ by $( \widehat \pi,\widehat \lambda)$.
\end{definition}
By construction, if $T$ is a lift of $S$, then $T$ is a symmetric IET. In particular,~\Cref{eq: def_Isymmetric} applies and $T=\mathcal I\circ T^{-1}\circ \mathcal I$.

We can define a matrix $\widehat \Omega$ that gives the translation vectors in terms of the length vector $\lambda$. We will not explain the construction of $\widehat \Omega$ in this paper, see~\cite[Section 3.3]{Avila:Resende} for details.

\subsection{Flat geometry}
\subsubsection{Half-translation surfaces}
Combinatorially, a half-translation surface $(X,q)$ can be defined by a collection of polygons in the complex plane whose sides are identified via translations and half-turns, considered up to scissors congruence. Outside a finite set, the vertical (linear) measured foliation is well-defined. Given a small horizontal interval $I \subset X$, considering the first return map in $I\times\{\pm 1\}$ of vertical geodesics, where a geodesic starting from $I\times\{1\}$
is taken in the positive vertical direction, and a geodesic starting from $I\times\{-1\}$ is taken in the negative direction, yields a linear involution $S=(\pi,\lambda)$ (see~\cite[Section 2]{boissy_dynamics_2009}).

Conversely, given a linear involution $S=(\pi,\lambda)$ on $I$, one can construct a surface $(X,q)$, containing $I$, and for which $S$ appears as the ``double'' first return map of the vertical foliation to $I$.
In fact, the supplementary data needed to reconstruct the surface $X$ are the {\em suspension data} (or the first return times). Given $\pi \in \mathcal C(\mathcal A)$ we define the set of suspension data over $S=(\pi,\lambda)$ as the convex open cone in $\mathbb R^{\mathcal A}$ given by

$$
\Theta_\pi = \left\{ \tau \in \mathbb R^{\mathcal A};
\begin{array}{ll}
\sum_{k\leq i} \tau_{\pi(k)} > 0 & \forall\ 1\leq i < m \\
\sum_{ k\leq i} \tau_{\pi(m+k)} < 0 &\forall\ 1\leq i < 2d-m
\end{array}
\right\}.
$$
The  half-translation surface associated to the suspension data $\tau$ will be denoted by $X:=X(\pi,\lambda,\tau)$ with the differential $dz^2$ (see~\cite[Section 3]{boissy_dynamics_2009}).

\subsubsection{Orientating double covering}
\label{sec:orientating}
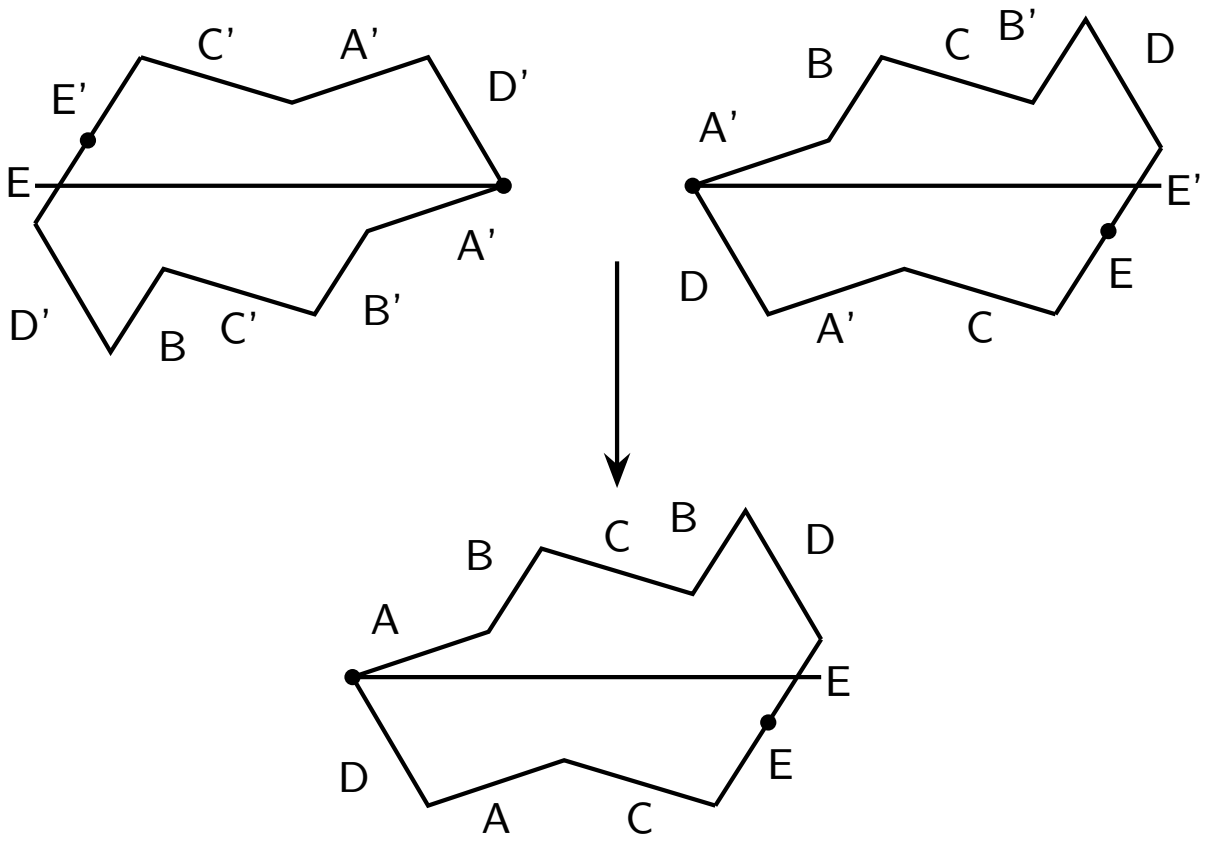
\begin{figure}[h]
\begin{tikzpicture}[
    scale=0.5, 
    every node/.style={scale=0.9, font=\scriptsize\sffamily},
    dot/.style={circle, fill=black, inner sep=1.2pt}
]

    \begin{scope}[shift={(-11.7,-2.5)}]
        \draw[thick] (0,0) -- (6.2,0);
        \node[dot] at (0,0) {};
        \draw[line width=0.8pt] (0,0) 
            -- ++(1.8,0.6)   node[midway, above left] {A}
            -- ++(0.7,1.1)   node[midway, above left] {B}
            -- ++(2.0,-0.6)  node[midway, above] {C}
            -- ++(0.7,1.1)   node[midway, above left] {B}
            -- ++(1.0,-1.7)  node[midway, above right] {D}
            coordinate (D-haut-fin-G);
        \draw[line width=0.8pt] (0,0)
            -- ++(1.0,-1.7)  node[midway, below left] {D}
            -- ++(1.8,0.6)   node[midway, below] {A}
            -- ++(2.0,-0.6)  node[midway, below] {C} coordinate (C-bas-fin-G);
        \path (C-bas-fin-G) -- (D-haut-fin-G) coordinate[midway] (midpoint-G);
        \draw[line width=0.8pt] (C-bas-fin-G) 
            -- (midpoint-G)    node[midway, right=1pt] {E}
            -- (D-haut-fin-G)  node[midway, right=2pt] {E};
        \node[dot] at (midpoint-G) {};
    \end{scope}

    \begin{scope}[shift={(-9.7,4)}]
        \draw[thick] (0,0) -- (-6.2,0);
        \node[dot] at (0,0) {};
        \draw[line width=0.8pt] (0,0) 
            -- ++(-1.0,1.7)   node[midway, above right] {D'}
            -- ++(-1.8,-0.6)  node[midway, above] {A'}
            -- ++(-2.0,0.6)   node[midway, above] {C'} coordinate (C-haut-fin-LG);
        \draw[line width=0.8pt] (0,0)
            -- ++(-1.8,-0.6)  node[midway, below right] {A'}
            -- ++(-0.7,-1.1)  node[midway, below right] {B'}
            -- ++(-2.0,0.6)   node[midway, below] {C'}
            -- ++(-0.7,-1.1)  node[midway, below right] {B}
            -- ++(-1.0,1.7)   node[midway, below left] {D'}
            coordinate (D-bas-fin-LG);
        \path (C-haut-fin-LG) -- (D-bas-fin-LG) coordinate[midway] (midpoint-LG);
        \draw[line width=0.8pt] (C-haut-fin-LG) 
            -- (midpoint-LG)    node[midway, left=1pt] {E'}
            -- (D-bas-fin-LG)  node[midway, left=2pt] {E};
        \node[dot] at (midpoint-LG) {};
    \end{scope}

    \begin{scope}[shift={(-7.2,4)}]
        \draw[thick] (0,0) -- (6.2,0);
        \node[dot] at (0,0) {};
        \draw[line width=0.8pt] (0,0) 
            -- ++(1.8,0.6)   node[midway, above left] {A'}
            -- ++(0.7,1.1)   node[midway, above left] {B}
            -- ++(2.0,-0.6)  node[midway, above] {C}
            -- ++(0.7,1.1)   node[midway, above left] {B'}
            -- ++(1.0,-1.7)  node[midway, above right] {D}
            coordinate (D-haut-fin-RG);
        \draw[line width=0.8pt] (0,0)
            -- ++(1.0,-1.7)  node[midway, below left] {D}
            -- ++(1.8,0.6)   node[midway, below] {A'}
            -- ++(2.0,-0.6)  node[midway, below] {C} coordinate (C-bas-fin-RG);
        \path (C-bas-fin-RG) -- (D-haut-fin-RG) coordinate[midway] (midpoint-RG);
        \draw[line width=0.8pt] (C-bas-fin-RG) 
            -- (midpoint-RG)    node[midway, right=1pt] {E}
            -- (D-haut-fin-RG)  node[midway, right=2pt] {E'};
        \node[dot] at (midpoint-RG) {};
    \end{scope}

    \draw[->, >=Stealth, thick] (-8.2,3) -- (-8.2,0);

\end{tikzpicture}

    \caption{
    \label{fig:GIET:double}
An example of a double covering construction over a surface $X(\pi,\lambda,\tau)$.
}
\end{figure}

We describe a combinatorial construction of the orientating double covering of a half-translation surface $X=X(\pi,\lambda,\tau)$.
Let $I$ be the horizontal interval of length $|\lambda|_{\pi}=\sum_{j\le m}\la_{\pi(j)}$ embedded into $X$.
We construct a lift $T=(\widehat \pi,\widehat \lambda)$ of $S$ as in~\Cref{sec:lift:involution}. To obtain a translation surface, we consider two polygons $P$ and $P'$ given by the suspension datum $\tau$ as follows: $P$ is the polygon obtained by the suspension data over $S$, and $P'$ is the image of $P$ under a 180-degree rotation. We then identify the sides in the same way as we did in~\Cref{sec:lift:involution}. See~\Cref{fig:GIET:double} below for an example. 
As a result, we obtain a translation surface $\widehat X$ equipped with an involution $\mathfrak I:\widehat X\to\widehat X$ satisfying $\mathfrak I(P)=P'$, $I'=\mathfrak I (I)$ and $\mathcal I=\mathfrak I|_{\widehat I}$. 

Consequently,~\Cref{eq: def_Isymmetric} admits the following geometric interpretation.
\begin{lemma}\label{lm:symmetric:flow}
    The vertical translation flow $(\phi_t)_{t\in\R}$ on the double cover $\widehat X$ satisfies $\phi_t=\mathfrak I\circ \phi_{-t}\circ \mathfrak I$.
\end{lemma}

\subsection{Rauzy--Veech induction}
\label{sec:Rauzy:Rokhlin}
A central tool for studying the dynamics of a typical IET (or more generally, of a linear involution) is the Rauzy--Veech induction.

Given a linear involution $S$, the Rauzy induction $\mathcal R(S)$ is defined as the first return map of $S$ to a smaller interval obtained from $I$ by removing the smaller rightmost interval between $I_{\pi(m)}$ and $I_{\pi(2d)}$. This defines a map $\mathcal R$ on $\bigsqcup_{\pi\in \mathcal C(\mathcal A)} \{\pi\} \times F_\pi$. It is well defined for almost every $S$ (with respect to the natural product measure on $\bigsqcup_{\pi\in \mathcal C(\mathcal A)} \{\pi\} \times F_\pi$), and the choice of the induction implies that 
$\mathcal R(S) \in G(\mathcal A)$. Thus it can be iterated infinitely many times for almost every parameters. If $n>0$ we will use the notation $\mathcal{R}^n(S)=:S^{(n)} = (I^{(n)},\lambda^{(n)})$.

The set $\bigsqcup_{\pi\in \mathcal C(\mathcal A)} \{\pi\} \times F_\pi$ decomposes into smaller subsets $\bigsqcup_{\pi\in \mathcal D} \{\pi\} \times F_\pi$ that are invariant under the action of the Rauzy induction. We refer to $\mathcal{D} \subset \mathcal{C}(\mathcal{A})$ as a Rauzy class. The map $\mathcal R$ naturally induces a {\em normalized Rauzy induction} $\widetilde{\mathcal{R}}$ on the projective space $\bigsqcup_{\pi\in \mathcal C(\mathcal A)} \{\pi\} \times \mathbb PF_\pi$ where $\mathcal{R}(S)$ is linearly rescaled by the total length of the interval on which $\mathcal{R}(S)$ is defined.

An important issue is that $\widetilde{\mathcal R}$ is {\em not} one-to-one. However, we can define Rauzy--Veech induction~$V$, which is essentially the natural extension of $\widetilde{\mathcal R}$. 
The domain of $V$ is $S(\mathcal D) = \bigsqcup_{\pi\in \mathcal D} \{\pi\} \times \mathbb PF_\pi \times \mathbb P\Theta_\pi$ (see~\cite[Section 7.4]{YoccozPisa} for the definition of $V$ in the case of IETs and~\cite[Section 2.2]{boissy_dynamics_2009} for linear involutions). The map $V$ is, up to co-dimension one sets, invertible.

The Rauzy--Veech induction is a powerful renormalization tool that allows one to prove the ergodicity of the Teichmüller geodesic flow: this is the fundamental result, obtained independently by Masur~\cite{masur_interval_1982} and Veech~\cite{veech_gauss_1982}.
\begin{NoNumberThm}[Masur; Veech]
For every Rauzy class $\mathcal{D}$ of irreducible permutations, the normalized Rauzy--Veech induction $V$ defined on the set $S(\mathcal{D})$ of suspensions over IETs is ergodic with respect to an invariant (infinite) measure.
\end{NoNumberThm}
An analogous result for quadratic differentials (and likewise for linear involutions) has been part of the folklore; however, to the best of our knowledge, no proof has appeared in the literature. We include here a brief proof. We mainly follow~\cite[Section 10.3]{YoccozPisa}.

\begin{theorem}\label{thm:ergodicity}
For every Rauzy class $\mathcal{D}$ of irreducible generalized permutations, the normalized Rauzy--Veech induction $V$ defined on the set $\mathcal S(\mathcal{D})$ of suspensions over linear involutions  is ergodic with respect to an invariant (infinite) measure.
\end{theorem}

This result was established by Veech~\cite{Veech1986} for the Teichmüller geodesic flow on connected components of the strata of the moduli spaces of quadratic differentials. However, since the map $V$ defined on $\mathcal S(\mathcal{D})$ is a covering of the Teichmüller geodesic flow, ergodicity on the covering is not guaranteed.

\begin{proof}[Proof of~\Cref{thm:ergodicity}]
As explained in~\cite{YoccozPisa}, it is equivalent to prove that the Zorich acceleration $V^\ast$ is ergodic with respect to the natural invariant measure. By Veech~\cite[Theorem 0.2]{Veech90}, the volume of the moduli space of quadratic differentials is finite, and so, the natural invariant measure on $\mathcal S(\mathcal D)$ is also finite (see~\cite[Section 5.2]{boissy_dynamics_2009} for details). Therefore, to prove ergodicity of $V^\ast$ we only need to establish a ``strongly positive property'' on the spaces $\Theta_\pi$ (see the lemma in~\cite[Section 10.3]{YoccozPisa} and~\cite[Definition 4.1 and Lemma 4.3]{AGY2006}):  the concatenation of $k$ complete paths, with $k\geq 3d-4$, is strongly positive path. A key step is to use~\cite[Proposition 2]{YoccozPisa} the concatenation of $k$ complete paths, with $k\geq 2d-3$, is a positive path. This combinatorial property clearly holds for linear involutions. Then, the rest of the proof of the lemma is identical, as the induction matrices coincide (and are positive).
\end{proof}

\section{Suitable permutations}\label{sec:suitable}
We introduce the notion of {\em suitable} permutations which are related to those of suitable strata (see~\Cref{sec:term}).
\begin{definition}
\label{def:suitable}
The generalized permutation $\pi$ is suitable if there exist two letters $A,B\in \mathcal A$ and 
two subsets of letters $\mathcal E, \mathcal F \subset \mathcal A$ (possibly empty) such that $\pi$ has the form
$$
\pi=\left(\begin{array}{ccccc}
\cdots & A & \mathcal E & A & \cdots \\
\cdots & B & \mathcal F & B & \cdots
\end{array}\right)
$$
with the property
\begin{itemize}
\item If $\alpha \in \mathcal A$ is a simple letter then $\alpha \in \mathcal E$ if and only if $\alpha \in \mathcal F$.
\item If $\alpha \in \mathcal E$ (resp., $ \mathcal F$) is a double letter then the two occurrences of $\alpha$ belongs to $\mathcal E$ (resp., $ \mathcal F$).
\end{itemize}
We will also refer to $A,B$ as suitable letters for $\pi$.
\end{definition}

\begin{example}
The permutations below are suitable with respect to the letters $A,B$
$$
\left(\begin{array}{cccccccc}
\cdots & A  & A & \cdots \\
\cdots & B & C & D& C& D & B & \cdots
\end{array}\right) \qquad
\left(\begin{array}{cccccccc}
\cdots & A  & C  & D &  A & \cdots \\
\cdots & B & E & D & E& C & B & \cdots
\end{array}\right),
$$
whereas these are not (for the letters $A,B$)
$$
\left(\begin{array}{cccccccc}
\cdots & A   & A & \cdots \\
\cdots & B & C & B & C & \cdots
\end{array}\right) \qquad
\left(\begin{array}{cccccccc}
\cdots & A  & C  &  A & \cdots \\
\cdots & B  & B & C &\cdots
\end{array}\right).
$$
\end{example}
We recall that the connected components of the strata of framed quadratic differentials are in bijection with the Rauzy classes of irreducible generalized permutations.
\begin{theorem}
\label{thm:suitable}
A Rauzy class of irreducible generalized permutations contains a suitable permutation if and only if the type of the singularities of the surfaces obtained as suspension satisfies one of three non-exclusive following conditions
\begin{enumerate}
\item there exists one singularity of order $2 \mod 4$, or
\item there exist at least $2$ singularities with the same odd order, or
\item There exist at least $4$ singularities of odd order.
\end{enumerate}
Equivalently, if a stratum $\cQ(\underline{\kappa})$ is different from
\begin{enumerate}
\item $\cQ(\kappa_1, \ldots, \kappa_s)$ where for all $i$, $\kappa_i \equiv 0 \mod 4$,
\item $\cQ(4k+1,4k'+3, \kappa_1, \ldots, \kappa_s)$ where for all $i$, $\kappa_i \equiv 0 \mod 4$ and $k,k'\in \mathbb Z_{\geq 0}$.
\end{enumerate}
then for any connected component $\mathcal C$ of $\cQ(\underline{\kappa})$, there exists a surface $X=X(\pi,\lambda,\tau) \in \mathcal C$ where $\pi$ is a suitable permutation.
\end{theorem}
\begin{proof}[Proof of~\Cref{thm:suitable}]
We will first prove the ``only if'' condition. Assume there is a suitable permutation $\pi$ in the Rauzy class associated to a connected component of a stratum $\cQ(\kappa_1,\dots,\kappa_n)$. The Gauss--Bonnet formula gives 
\begin{equation}
\label{eq:GB}
\sum_{i=1}^{n} \kappa_i = 4g-4,
\end{equation}
where $g$ is the genus of some suspension datum over the irreducible permutation $\pi$. 
The property of the decomposition in~\Cref{def:suitable} implies that the set of singularities splits into two subsets of singularities of order $(\kappa_1,\dots,\kappa_k)$ (those that are contained in the middle block  corresponding to the set of letters $A,B,\mathcal E,\mathcal F$) and 
$(\kappa_{k+1},\dots,\kappa_n)$ (those that are not contained in the middle block). We consider the permutation $\pi'$ obtained from $\pi$ by removing the set of letters $\mathcal E,\mathcal F$. We claim that $\pi'$ is still irreducible, otherwise a decomposition of $\pi'$ would give a decomposition of $\pi$ (see~\cite[Definition 3.1]{boissy_dynamics_2009}). Thus there exists a suspension datum, of genus $g'$, over $\pi'$. The set of singularities of $\pi'$ is $(\kappa_{k+1},\dots,\kappa_n,-1,-1)$ (the two poles correspond to the two double letters $A$ and $B$ on the top and on the bottom). Similarly to~\Cref{eq:GB}, the Gauss-Bonnet formula gives
$$
\sum_{i=k+1}^{n} \kappa_i - 1 -1 = 4g'-4.
$$
Hence $\sum_{i=1}^{k} \kappa_i \equiv \sum_{i=k+1}^{n} \equiv 2 \mod 4$. This leads to our necessary condition, namely this rules out the strata $\cQ(\kappa_1, \ldots, \kappa_s)$ and 
$\cQ(4k+1,4k'+3, \kappa_1, \ldots, \kappa_s)$, where for all $i$, $\kappa_i \equiv 0 \mod 4$.

\noindent Now we will prove that the condition is sufficient. We first restrict our attention to the strata, without considering their connected components. At the end of the proof, we will then discuss the specific cases where the strata are not connected. 

\noindent We consider, for $l\geq 0$, the following (reducible) block:
\begin{equation}
\label{eq:block}
\left(\begin{array}{ccccccccc}
 A & C_1 & C_2 & \cdots & C_l & A  \\
 B & C_l & C_{l-1} & \cdots & C_1 & B 
\end{array}\right)
\end{equation}
defined over the alphabet $\{A,B,C_1,\dots,C_l\}$. A straightforward computation yields the following cone angles for the singularities in the block
\begin{enumerate}
\item if $l=2k$ is even then there are two singularities, each of angle $(l+1) \pi$, and
\item if $l=2k+1$ is odd then there is a single singularity of angle $2(l+1)\pi$.
\end{enumerate}
Recall that the cone angle around the singularity of order $\kappa_i$ is $(\kappa_i+2)\pi$. 

For each  stratum, we will construct a suitable permutation by inserting the block~(\ref{eq:block}) above for an appropriate parameter $l$. More concretely, let us consider a stratum with a singularity pattern $\cQ(\kappa_1,\dots,\kappa_n)$. Pick a permutation $\pi$ defined over the alphabet $\mathcal{A}$ that belongs to the corresponding Rauzy class. We perform the following surgery on $\pi$. Let us fix a singularity, say of order $\kappa _{1}$, which corresponds to two letters $D,E\in \mathcal A$ on the top and bottom intervals, respectively (see~\Cref{fig:IET:block}). 
\begin{figure}[htbp]
    \includegraphics[width=1\linewidth]{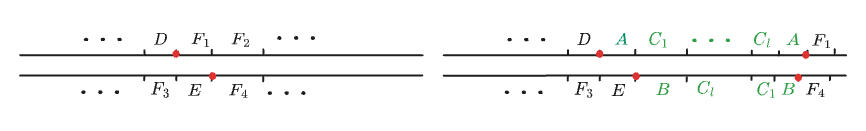}
\caption{Inserting the block~(\ref{eq:block}) in a permutation. The red singularity has a cone angle increased by $2\pi$ after the surgery.}
\label{fig:IET:block}
\end{figure}

We consider the new permutation $\hat{\pi}$, defined on the alphabet $\hat{\mathcal A} = \mathcal A \cup \{A,B,C_1,\dots,C_l \}$, obtained by inserting the block~(\ref{eq:block}) immediately to the right of the letters $D$ and $E$. This operation keeps the orders of all other singularities unchanged, except for the one corresponding to $\kappa _{1}$, which is increased by $2\pi$. Consequently, we obtain a stratum containing the {\em suitable} permutation $\hat{\pi}$, with singularities pattern
\begin{enumerate}
\item $\cQ(\kappa_1+2,\kappa_2,\dots,\kappa_n,2k-1,2k-1)$ if $l=2k \geq 0$ is even.
\item $\cQ(\kappa_1+2,\kappa_2,\dots,\kappa_n,4k+2)$ if $l=2k+1 \geq 1$ is odd.
\end{enumerate}
{\em We will refer to this construction as a type-$1$ construction with parameter $l$}. 

\noindent A similar approach can be applied using two distinct singularities of orders $\kappa_1$ and $\kappa_2$. Again, the orders of all other singularities remain unchanged, except for these two, which are each increased by $\pi$. Therefore, we obtain a stratum containing the {\em suitable} permutation $\hat{\pi}$,
with singularities pattern
\begin{enumerate}
\item $\cQ(\kappa_1+1,\kappa_2+1,\kappa_3,\dots,\kappa_n,2k-1,2k-1)$ if $l=2k \geq 0$ is even.
\item $\cQ(\kappa_1+1,\kappa_2+1,\kappa_3,\dots,\kappa_n,4k+2)$  if $l=2k+1 \geq 1$ is odd.
\end{enumerate}
{\em We will refer to this construction as a type-$2$ construction with parameter $l$}.

\noindent We are now ready to apply these constructions to obtain all the desired strata. We fix $\cQ:=\cQ(\kappa_1,\dots,\kappa_n)$ satisfying one of the three necessary conditions in the statement of the theorem. 

\noindent  {\bf (1) There exists one singularity of order $2 \mod 4$}. Say it is $\kappa_n=4k+2$ for some $k\geq 0$. 
We start from the stratum $\cQ(\kappa_1-2,\kappa_2,\dots,\kappa_{n-1})$. If it is non empty, then we can apply the type-$1$ construction with parameter $l=2k+1$ to obtain a suitable permutation in $\cQ(\kappa_1-2 + 2,\kappa_2,\dots,\kappa_{n-1},2k+2)=\cQ$ and we are done. Otherwise, $\cQ(\kappa_1-2,\kappa_2,\dots,\kappa_{n-1})$ is one of the possible empty strata below~\cite{MS-CMH}
\begin{equation}
\label{eq:empty}
\cQ(0), \cQ(4), \cQ(-1,1), \cQ(1,3).
\end{equation}
In the first two cases, we can start from a permutation $\pi$ in the Rauzy class corresponding to the connected component of $\cH(0)$ or $\cH(2)$, and apply again the type-$1$ construction. We will obtain an {\em irreducible} suitable permutation in the Rauzy class corresponding to $\cQ(2,4k+2)$, or $\cQ(6,4k+2)$ as desired.

\noindent For the two other cases, we proceed as follows. The stratum $\cQ$ is one of the possible
$$
\cQ(3,3,4k+2),\ \cQ(1,5,4k+2),\  \cQ(1,1,4k+1),\ \cQ(-1,3,4k+2).
$$
For $\cQ(3,3,4k+2)$ we apply the type-$2$ construction to $\cQ(2,2)$. \\
For $\cQ(1,5,4k+2)$ we apply the type-$1$ construction to $\cQ(-1,5)$. \\
For $\cQ(1,1,4k+2)$ we apply the type-$2$ construction to $\cH(0,0)$. \\
For $\cQ(-1,3,4k+2)$ we apply the type-$2$ construction to the (reducible) permutation 
$\bigl( \begin{smallmatrix} D & D & \dots & E & F \\ & F & \dots & E & \end{smallmatrix} \bigr)$.\\
A straightforward computation yields the result that the resulting surface belongs to $\cQ(-1,3,4k+2)$. This ends this first case. 

\noindent {\bf (2) There exist at least $2$ singularities with the same odd order}. Say it is $\kappa_n=\kappa_{n-1}=2k-1$ for some $k\geq 0$. The proof is similar, and we will use the construction with even parameters $l=2k \geq 0$. Since $\sum_{i=1}^n \kappa_i \equiv 0 \mod 4$ we necessarily have $n\geq 3$. We start from the stratum $\cQ(\kappa_1-1,\kappa_2-1,\dots,\kappa_{n-1})$. If it is non empty, then we can apply the type-$2$ construction with parameter $l=2k$ to obtain a suitable permutation in $\cQ$ and we are done. Otherwise, as above, $\cQ(\kappa_1-1,\kappa_2-1,\dots,\kappa_{n-1})$ is one of the empty strata in~\Cref{eq:empty}.
Similarly, in the first two cases, we can start from a permutation $\pi$ in the Rauzy class corresponding to the connected component of $\cH(0)$ or $\cH(2)$, and apply again the type-$2$ construction.

For the two other cases, we have that $\cQ$ is one of the possible strata:
$$
\cQ(3,3,2k-1,2k-1),\ \cQ(1,5,2k-1,2k-1),\  \cQ(1,1,2k-1,2k-1),\ \cQ(-1,3,2k-1,2k-1).
$$
As before, the conclusion follows by applying the above constructions. 

\noindent {\bf (3) There exist at least $4$ singularities of odd order}. Necessarily, there are two odd order  singularities, say $\kappa_n$ and $\kappa_{n-1}$, such that $\kappa_n\equiv \kappa_{n-1} \mod 4$. Equivalently $\kappa_n +  \kappa_{n-1} = 4k+ 2$ for some $k\geq 0$. We can assume $k>0$, otherwise $\kappa_n = \kappa_{n-1} = 1$ and we  conclude with the previous case.

In this situation, we need another construction, similarly to type-$1$ and type-$2$. We start with the following block

\begin{equation}
\label{eq:block:2}
\left(\begin{array}{ccccccccccccc}
A & D & C_1 & C_2 & \cdots & C_3 & C_{2k'+2} & D & C_{2k'+3} & C_{2k'+4} &  \cdots & C_{2k} & A \\
 B & C_{2k} & C_{2k-1} & \cdots  & \cdots& \cdots& \cdots& \cdots& \cdots& \cdots& C_2 & C_1 & B 
\end{array}\right)
\end{equation}
with $0 \leq k'< k-1$. A direct computation shows that the singularity type is $(\kappa,\kappa')$, where $\kappa = 2k'+1$ and $\kappa+\kappa' = 4k+2$.

We are now ready to finish the proof of this case. We start from the stratum $\cQ(\kappa_1-1,\kappa_2-1,\dots,\kappa_{n-2})$. If it is non empty, then we can insert the block~(\ref{eq:block:2})  to obtain a suitable permutation in $\cQ$ and we are done. Otherwise, as above, $\cQ(\kappa_1-1,\kappa_2-1,\dots,\kappa_{n-1})$ is one of the empty strata in~\Cref{eq:empty}.

Similarly, in the first two cases, we can start from a permutation $\pi$ in the Rauzy class corresponding to the connected component of $\cH(0)$ or $\cH(2)$, and apply again the type-$2$ construction. For the two remaining cases $\cQ(-1,1)$ and $\cQ(1,3)$ the conclusion follows also by applying a construction similar to the case (1).

\noindent We now address the case of non-connected strata. The classification is given by~\cite{L-ENS,Chen-Moller}, and the representatives of the Rauzy classes are provided by~\cite{ZJMD}. 
In the preceding constructions, we can check that all resulting examples can be made non-hyperelliptic, except when the stratum is connected and coincides with its hyperelliptic component.

We therefore now need to construct examples in the hyperelliptic and sporadic connected components. We used~\cite{sagemath,sage-flatsurf} for the computations. 

\noindent {\bf (4) Hyperelliptic connected components}. We first consider the three families of hyperelliptic connected components given in~\cite{LanneauHyp}. For $l\geq 0$ and $l'\geq 0$, we construct the following irreducible permutation:
$$
\left(\begin{array}{ccccccccccccc}
 A & C & E_1 & E_2 & \cdots & E_l & C & F_1 & F_2 & \cdots & F_{l'} & B  \\
 B & F_{l'} & F_{l'-1} & \cdots & F_1  & D &  E_l & E_{l-1} & \cdots & E_1 & D & A
\end{array}\right).
$$
It is suitable, with suitable letters $C$ and $D$. A straightforward calculation shows that it is hyperelliptic, with its singularity type determined by the following values:
$$
\begin{array}{l|cc}
\mathrm{connected\ component} & l & l' \\
\hline \hline
\cQ^{\mathrm{hyp}}(4k+2,4k'+2) & 2k+1 &  2k' \\
\cQ^{\mathrm{hyp}}(4k+2,2k'+1,2k'+1) & 2k+1 &  2k'+1 \\
\cQ^{\mathrm{hyp}}(2k+1,2k+1,2k'+1,2k'+1) & 2k &  2k'+1 \\
\end{array}
$$
This ends the proof in this case. 

\noindent {\bf (5) Sporadic connected components}.
We now only need to consider the sporadic connected components, whose list is given by
$\cQ(-1,9)$, $\cQ(-1,3,6)$, $\cQ(-1,3,3,3)$, $\cQ(12)$, $\cQ(3,9)$, $\cQ(6,6)$, $\cQ(6,3,3)$ and $\cQ(3,3,3,3)$. 
Restricting to those that satisfy the hypothesis of the theorem, we obtain a shorter list. For each of them we give an explicit suitable permutation:
$$
\begin{array}{l|l|c}
\mathrm{connected\ components} & \mathrm{suitable\ permutation} & \mathrm{suitable\ letters} \\
\hline \hline
\cQ(-1,3,6)^{\mathrm{reg}} &\left( \begin{smallmatrix}
0 &1& 2& 3& 2& 4& 5\\
5 &6& 3& 7& 7& 6& 0& 4& 1 \end{smallmatrix} \right) & \{2,6\}\\
\cQ(-1,3,6)^{\mathrm{irr}} &\left( \begin{smallmatrix}
0 &1 &2 &2 &3 &1 &4 &5 &6 &4\\
5 &0 &7 &3 &7 &6 \end{smallmatrix} \right) & \{1,7\} \\
\hline
\cQ(-1,3,3,3)^{\mathrm{reg}} &\left( \begin{smallmatrix}
0 &1 &2 &3 &4 &5 &3 &4 &1 &6 &6\\
7 &8 &5 &2 &8 &0 &7 \end{smallmatrix} \right) & \{1,8\} \\
\cQ(-1,3,3,3)^{\mathrm{irr}} &\left( \begin{smallmatrix}
0 &1 &2 &3 &4 &0 &5 &6\\
7 &5 &7 &6& 8& 4& 3& 2& 1& 8\end{smallmatrix} \right) & \{0,8\} \\
\hline
\cQ(6,6)^{\mathrm{reg}} &\left( \begin{smallmatrix}
0 &1 &2 &3 &4 &5 &2 &6 &7 &6\\
1 &8& 3& 5& 4& 8& 0& 7 \end{smallmatrix} \right) & \{2,8\}\\
\cQ(6,6)^{\mathrm{irr}} &\left( \begin{smallmatrix}
0 &1 &2 &3 &4 &1 &5 &6 &5\\
6 &7 &8 &4 &3 &2 &8 &0 &7 \end{smallmatrix} \right) & \{1,8\} \\
\hline
\cQ(6,3,3)^{\mathrm{reg}} &\left( \begin{smallmatrix}
0 &1 &2 &1 &2 &0 &3 &4 &3\\
4 &5 &6 &7 &6 &7 &5& 8& 9& 8& 9 \end{smallmatrix} \right) & \{0,5\}\\
\cQ(6,3,3)^{\mathrm{irr}} &\left( \begin{smallmatrix}
0 &1 &2 &3 &4 &5 &1 &6 &7 &6\\
8 &5 &4 &3 &2 &8 &7 &9&0& 9 \end{smallmatrix} \right) & \{1,8\} \\
\hline
\cQ(3,3,3,3)^{\mathrm{reg}} &\left( \begin{smallmatrix}
0& 1& 2& 3& 4& 5& 6& 5& 3& 7& 8& 7\\
8& 2& 1& 0& 9& 6& 10& 4& 10& 9 \end{smallmatrix} \right) & \{3,9\}\\
\cQ(3,3,3,3)^{\mathrm{irr}} &\left( \begin{smallmatrix}
0 &1 &2 &3 &4 &5& 6& 5& 3& 7& 8& 7\\
8 &2 &1 &0 &9 &6 &10& 4& 10& 9 \end{smallmatrix} \right) & \{3,9\} \\
\hline
\end{array}
$$
This ends the proof of~\Cref{thm:suitable}.
\end{proof}

\section{Abelian coverings and cocycles} \label{sec: oddfunctions}
The aim of this section is to describe a geometric construction of abelian covering of a flat surface $X$ given in terms of suspension data.

\subsection{Cocycles}
As in~\Cref{sec:orientating}, we consider $X=X(\pi,\lambda,\tau)$ a flat surface, and $p : \widehat{X} \longrightarrow X$ a double cover, equipped with the involution $\mathfrak I$. By~\Cref{lm:symmetric:flow} the vertical translation flow $(\phi_t)_{t\in\R}$ on $\widehat{X}$ satisfies 
$$
\phi_t=\mathfrak I\circ \phi_{-t}\circ 
\mathfrak I,
$$
and the interval exchange map $T$, which is the first return map to $\widehat I$ via $\phi$, is $\mathcal I$-symmetric.

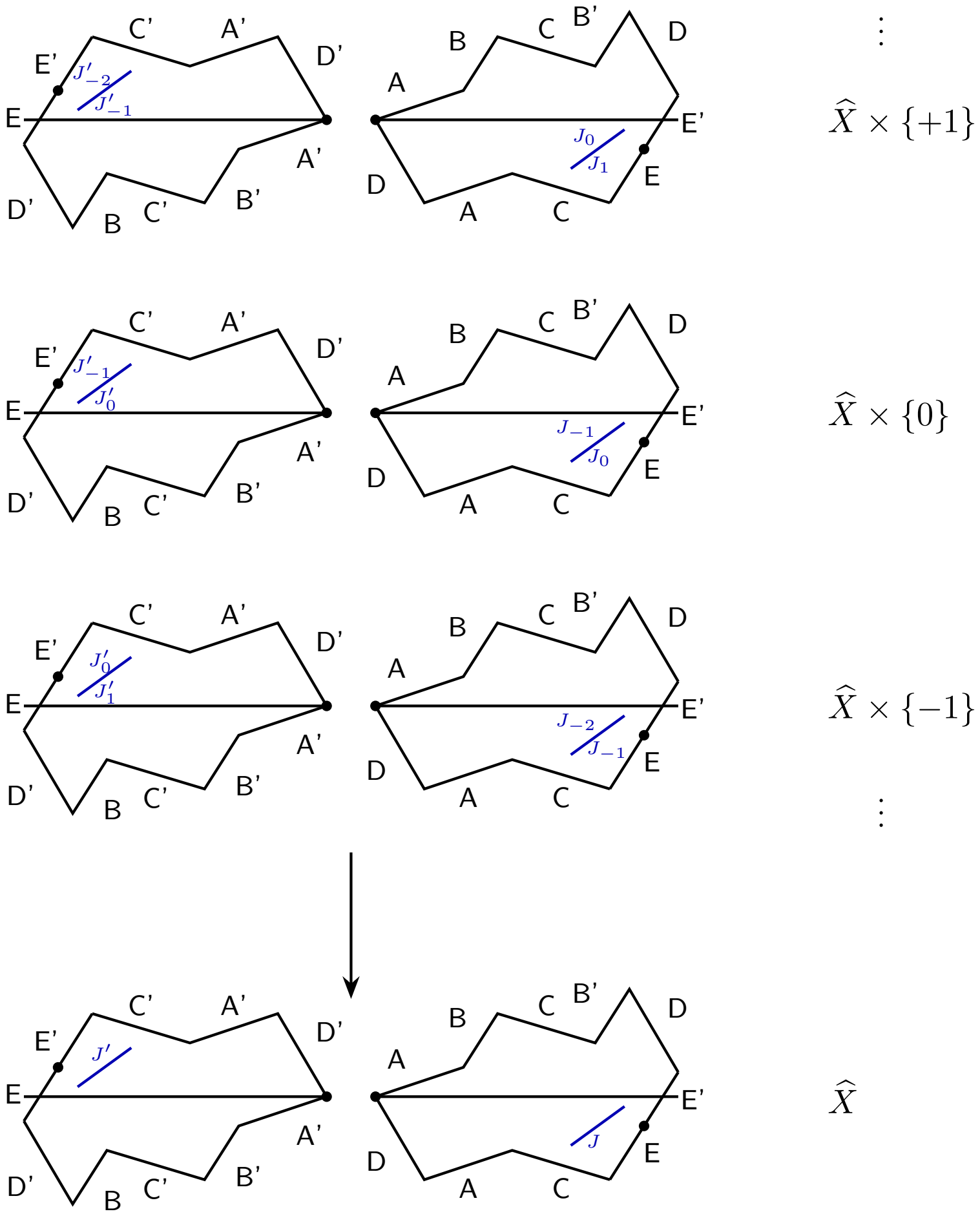
\begin{figure}[h]
\begin{tikzpicture}[
    scale=0.5, 
    every node/.style={scale=0.9, font=\scriptsize\sffamily},
    dot/.style={circle, fill=black, inner sep=1.2pt}
]
\begin{scope}[shift={(0,-2)}]

    \begin{scope}[shift={(-0.5,4)}]
        \draw[thick] (0,0) -- (-6.2,0);
        \node[dot] at (0,0) {};
        \draw[line width=0.8pt] (0,0) 
            -- ++(-1.0,1.7)   node[midway, above right] {D'}
            -- ++(-1.8,-0.6)  node[midway, above] { A'}
            -- ++(-2.0,0.6)   node[midway, above] {C'} coordinate (C-haut-fin-LG1);
        \draw[line width=0.8pt] (0,0)
            -- ++(-1.8,-0.6)  node[midway, below right] {A'}
            -- ++(-0.7,-1.1)  node[midway, below right] {B'}
            -- ++(-2.0,0.6)   node[midway, below] {C'}
            -- ++(-0.7,-1.1)  node[midway, below right] {B} 
            -- ++(-1.0,1.7)   node[midway, below left] {D'}
            coordinate (D-bas-fin-LG1);
        \path (C-haut-fin-LG1) -- (D-bas-fin-LG1) coordinate[midway] (midpoint-LG1);
        \draw[line width=0.8pt] (C-haut-fin-LG1) 
            -- (midpoint-LG1)    node[midway, left=1pt] {E'}
            -- (D-bas-fin-LG1)  node[midway, left=2pt] {E};
        \node[dot] at (midpoint-LG1) {};
        \draw[thick, blue!70!black] (-4,1) -- (-5.1,0.2)
        node[midway, above=5pt, left=-7pt] {$\scriptstyle J'$};

    \end{scope}
   
    \begin{scope}[shift={(0.5,4)}]
        \draw[thick] (0,0) -- (6.2,0);
        \node[dot] at (0,0) {};
        \draw[line width=0.8pt] (0,0) 
            -- ++(1.8,0.6)   node[midway, above left] {A}
            -- ++(0.7,1.1)   node[midway, above left] {B}
            -- ++(2.0,-0.6)  node[midway, above] {C}
            -- ++(0.7,1.1)   node[midway, above left] {B'}
            -- ++(1.0,-1.7)  node[midway, above right] {D}
            coordinate (D-haut-fin-RG1);
        \draw[line width=0.8pt] (0,0)
            -- ++(1.0,-1.7)  node[midway, below left] {D}
            -- ++(1.8,0.6)   node[midway, below] {A}
            -- ++(2.0,-0.6)  node[midway, below] {C} coordinate (C-bas-fin-RG1);
        \path (C-bas-fin-RG1) -- (D-haut-fin-RG1) coordinate[midway] (midpoint-RG1);
        \draw[line width=0.8pt] (C-bas-fin-RG1) 
            -- (midpoint-RG1)    node[midway, right=1pt] {E}
            -- (D-haut-fin-RG1)  node[midway, right=2pt] {E'};
        \node[dot] at (midpoint-RG1) {};
        \draw[thick, blue!70!black] (4,-1) -- (5.1,-0.2)
            node[midway, above=-5pt, right=-8pt] {$\scriptstyle J$};

        \node[right, font=\small] at (9,0) {$\widehat X$};
    \end{scope}
\end{scope}

\begin{scope}[shift={(0,6)}]
    \begin{scope}[shift={(-0.5,4)}]
        \draw[thick] (0,0) -- (-6.2,0);
        \node[dot] at (0,0) {};
        \draw[line width=0.8pt] (0,0) 
            -- ++(-1.0,1.7)   node[midway, above right] {D'}
            -- ++(-1.8,-0.6)  node[midway, above] {A'}
            -- ++(-2.0,0.6)   node[midway, above] {C'} coordinate (C-haut-fin-LG2);
        \draw[line width=0.8pt] (0,0)
            -- ++(-1.8,-0.6)  node[midway, below right] {A'}
            -- ++(-0.7,-1.1)  node[midway, below right] {B'}
            -- ++(-2.0,0.6)   node[midway, below] {C'}
            -- ++(-0.7,-1.1)  node[midway, below right] {B} 
            -- ++(-1.0,1.7)   node[midway, below left] {D'}
            coordinate (D-bas-fin-LG2);
        \path (C-haut-fin-LG2) -- (D-bas-fin-LG2) coordinate[midway] (midpoint-LG2);
        \draw[line width=0.8pt] (C-haut-fin-LG2) 
            -- (midpoint-LG2)    node[midway, left=1pt] {E'}
            -- (D-bas-fin-LG2)  node[midway, left=2pt] {E};
        \node[dot] at (midpoint-LG2) {};
        \draw[thick, blue!70!black] (-4,1) -- (-5.1,0.2)
        node[midway, above=5pt, left=-7pt] {$\scriptstyle J'_{0}$}
            node[midway, above=-5pt, right=-8pt] {$\scriptstyle J'_{1}$};
    \end{scope}
   
    \begin{scope}[shift={(0.5,4)}]
        \draw[thick] (0,0) -- (6.2,0);
        \node[dot] at (0,0) {};
        \draw[line width=0.8pt] (0,0) 
            -- ++(1.8,0.6)   node[midway, above left] {A}
            -- ++(0.7,1.1)   node[midway, above left] {B}
            -- ++(2.0,-0.6)  node[midway, above] {C}
            -- ++(0.7,1.1)   node[midway, above left] {B'}
            -- ++(1.0,-1.7)  node[midway, above right] {D}
            coordinate (D-haut-fin-RG2);
        \draw[line width=0.8pt] (0,0)
            -- ++(1.0,-1.7)  node[midway, below left] {D}
            -- ++(1.8,0.6)   node[midway, below] {A}
            -- ++(2.0,-0.6)  node[midway, below] {C} coordinate (C-bas-fin-RG2);
        \path (C-bas-fin-RG2) -- (D-haut-fin-RG2) coordinate[midway] (midpoint-RG2);
        \draw[line width=0.8pt] (C-bas-fin-RG2) 
            -- (midpoint-RG2)    node[midway, right=1pt] {E}
            -- (D-haut-fin-RG2)  node[midway, right=2pt] {E'};
        \node[dot] at (midpoint-RG2) {};
        \draw[thick, blue!70!black] (4,-1) -- (5.1,-0.2)
        node[midway, above=4pt, left=-4pt] {$\scriptstyle J_{-2}$}
            node[midway, above=-5pt, right=-8pt] {$\scriptstyle J_{-1}$};
\node[right, font=\small] at (9,0) {$\widehat X \times \{-1\}$};
\node[right, font=\small] at (10,-2) {$\vdots$};
    \end{scope}
\end{scope}

\begin{scope}[shift={(0,12)}]

    \begin{scope}[shift={(-0.5,4)}]
        \draw[thick] (0,0) -- (-6.2,0);
        \node[dot] at (0,0) {};
        \draw[line width=0.8pt] (0,0) 
            -- ++(-1.0,1.7)   node[midway, above right] {D'}
            -- ++(-1.8,-0.6)  node[midway, above] {A'}
            -- ++(-2.0,0.6)   node[midway, above] {C'} coordinate (C-haut-fin-LG3);
        \draw[line width=0.8pt] (0,0)
            -- ++(-1.8,-0.6)  node[midway, below right] {A'}
            -- ++(-0.7,-1.1)  node[midway, below right] {B'}
            -- ++(-2.0,0.6)   node[midway, below] {C'}
            -- ++(-0.7,-1.1)  node[midway, below right] {B} 
            -- ++(-1.0,1.7)   node[midway, below left] {D'}
            coordinate (D-bas-fin-LG3);
        \path (C-haut-fin-LG3) -- (D-bas-fin-LG3) coordinate[midway] (midpoint-LG3);
        \draw[line width=0.8pt] (C-haut-fin-LG3) 
            -- (midpoint-LG3)    node[midway, left=1pt] {E'}
            -- (D-bas-fin-LG3)  node[midway, left=2pt] {E};
        \node[dot] at (midpoint-LG3) {};
        \draw[thick, blue!70!black] (-4,1) -- (-5.1,0.2)
        node[midway, above=5pt, left=-7pt] {$\scriptstyle J'_{-1}$}
            node[midway, above=-5pt, right=-8pt] {$\scriptstyle J'_{0}$};
    \end{scope}
    
    \begin{scope}[shift={(0.5,4)}]
        \draw[thick] (0,0) -- (6.2,0);
        \node[dot] at (0,0) {};
        \draw[line width=0.8pt] (0,0) 
            -- ++(1.8,0.6)   node[midway, above left] {A}
            -- ++(0.7,1.1)   node[midway, above left] {B}
            -- ++(2.0,-0.6)  node[midway, above] {C}
            -- ++(0.7,1.1)   node[midway, above left] {B'}
            -- ++(1.0,-1.7)  node[midway, above right] {D}
            coordinate (D-haut-fin-RG3);
        \draw[line width=0.8pt] (0,0)
            -- ++(1.0,-1.7)  node[midway, below left] {D}
            -- ++(1.8,0.6)   node[midway, below] {A}
            -- ++(2.0,-0.6)  node[midway, below] {C} coordinate (C-bas-fin-RG3);
        \path (C-bas-fin-RG3) -- (D-haut-fin-RG3) coordinate[midway] (midpoint-RG3);
        \draw[line width=0.8pt] (C-bas-fin-RG3) 
            -- (midpoint-RG3)    node[midway, right=1pt] {E}
            -- (D-haut-fin-RG3)  node[midway, right=2pt] {E'};
        \node[dot] at (midpoint-RG3) {};
        \draw[thick, blue!70!black] (4,-1) -- (5.1,-0.2)
        node[midway, above=4pt, left=-4pt] {$\scriptstyle J_{-1}$}
            node[midway, above=-5pt, right=-8pt] {$\scriptstyle J_{0}$};
\node[right, font=\small] at (9,0) {$\widehat X \times \{0\}$};
    \end{scope}
\end{scope}

\begin{scope}[shift={(0,18)}]
   
    \begin{scope}[shift={(-0.5,4)}]
        \draw[thick] (0,0) -- (-6.2,0);
        \node[dot] at (0,0) {};
        \draw[line width=0.8pt] (0,0) 
            -- ++(-1.0,1.7)   node[midway, above right] {D'}
            -- ++(-1.8,-0.6)  node[midway, above] {A'}
            -- ++(-2.0,0.6)   node[midway, above] {C'} coordinate (C-haut-fin-LG4);
        \draw[line width=0.8pt] (0,0)
            -- ++(-1.8,-0.6)  node[midway, below right] {A'}
            -- ++(-0.7,-1.1)  node[midway, below right] {B'}
            -- ++(-2.0,0.6)   node[midway, below] {C'}
            -- ++(-0.7,-1.1)  node[midway, below right] {B} 
            -- ++(-1.0,1.7)   node[midway, below left] {D'}
            coordinate (D-bas-fin-LG4);
        \path (C-haut-fin-LG4) -- (D-bas-fin-LG4) coordinate[midway] (midpoint-LG4);
        \draw[line width=0.8pt] (C-haut-fin-LG4) 
            -- (midpoint-LG4)    node[midway, left=1pt] {E'}
            -- (D-bas-fin-LG4)  node[midway, left=2pt] {E};
        \node[dot] at (midpoint-LG4) {};
        \draw[thick, blue!70!black] (-4,1) -- (-5.1,0.2)
        node[midway, above=5pt, left=-7pt] {$\scriptstyle J'_{-2}$}
            node[midway, above=-5pt, right=-8pt] {$\scriptstyle J'_{-1}$};

    \end{scope}
   
    \begin{scope}[shift={(0.5,4)}]
        \draw[thick] (0,0) -- (6.2,0);
        \node[dot] at (0,0) {};
        \draw[line width=0.8pt] (0,0) 
            -- ++(1.8,0.6)   node[midway, above left] {A}
            -- ++(0.7,1.1)   node[midway, above left] {B}
            -- ++(2.0,-0.6)  node[midway, above] {C}
            -- ++(0.7,1.1)   node[midway, above left] {B'}
            -- ++(1.0,-1.7)  node[midway, above right] {D}
            coordinate (D-haut-fin-RG4);
        \draw[line width=0.8pt] (0,0)
            -- ++(1.0,-1.7)  node[midway, below left] {D}
            -- ++(1.8,0.6)   node[midway, below] {A}
            -- ++(2.0,-0.6)  node[midway, below] {C} coordinate (C-bas-fin-RG4);
        \path (C-bas-fin-RG4) -- (D-haut-fin-RG4) coordinate[midway] (midpoint-RG4);
        \draw[line width=0.8pt] (C-bas-fin-RG4) 
            -- (midpoint-RG4)    node[midway, right=1pt] {E}
            -- (D-haut-fin-RG4)  node[midway, right=2pt] {E'};
        \node[dot] at (midpoint-RG4) {};
        \draw[thick, blue!70!black] (4,-1) -- (5.1,-0.2)
            node[midway, above=4pt, left=-4pt] {$\scriptstyle J_0$}
            node[midway, above=-5pt, right=-8pt] {$\scriptstyle J_{1}$};
        \node[right, font=\small] at (9,0) {$\widehat X \times \{+1\}$};
        \node[right, font=\small] at (10,2) {$\vdots$};
    \end{scope}
\end{scope}

    \draw[->, >=Stealth, thick] (0,7) -- (0,4);

\end{tikzpicture}
    \caption{
    \label{fig:GIET:covering}
    The construction of the infinite translation surface $\mathcal X$. We have a randomly chosen blue interval on $X$. On $\widehat X$, which is the orientating double cover of $X$, the intervals $J$ and $J'$ form a lift of $J$. They are slits along which we cut $\widehat X$. We illustrate the way the copies are glued by labeling the different lifts of $J$ and $J'$ to $\mathcal X$. The covering is virtually recurrent, namely it is given by the cocycle $\gamma=J-J' \in H_1(\widehat X,\Sigma,\mathbb Z)$ and $\int_\gamma \widehat \omega = 0$.}
\end{figure}

Let now $k\in \N_{>0}$ and let $J_1,\ldots, J_k\subset \widehat X$ be $k$ intervals, all transverse to the vertical flow $\phi$. Consider also $k$ intervals $J_1',\ldots, J_k'\subset \widehat X$, where $J_j'=\mathfrak I(J_j)$. 
Let $G$ be an abelian group generated by $k$ elements. We construct the abelian cover $\widehat X\times G$ of $\widehat X$ as in the introduction. See~\Cref{fig:GIET:covering} below for an example of a $G = \mathbb Z$ covering over the example of~\Cref{fig:GIET:double}.

A convenient way to encode the dynamics of the vertical translation flow $\Phi$ on the cover is to study the first-return map $T_F$ to the subset $\widehat I\times G$. To describe the map $T_F$ we will make use of the following well-known notion. For every $x\in \widehat I$ we consider $\mathcal{O}(x)=\bigcup_{t\in[0,r(x))}\phi_t(x)$, where $r(x)$ is the first return time of $x$ to $\widehat I$ via $\phi$. \begin{proposition}\label{prop: cocycleform}
$T_F$ is a skew product over $T$, given by the formula
\[
T_F(x,g)=(Tx,g+F(x)),
\]
where the cocycle $F:\widehat I\to G$ is a piecewise constant function given by 
\begin{equation}\label{eq: defcocycle}
F=\sum_{j=1}^k f_j,
\end{equation}
where
\begin{equation}\label{eq: f_oddness}
f_j(x)=\left(\#\{\text{intersections of }\mathcal O(x)\text{ with }J_j\}-
\#\{\text{intersections of }\mathcal O(x)\text{ with }J_j'\}\right)\cdot g_j.
\end{equation}
\end{proposition}
\begin{remark}
Since for typical choice of $(\lambda, \tau)\in \mathbb PF_\pi \times \mathbb P\Theta_\pi$, the translation flow $\phi$ on $\widehat X$ is ergodic, to prove ergodicity of $\Phi$, it is enough to show that $T_F$ is ergodic with respect to the product of Lebesgue and counting measure on $G$.
\end{remark}

\subsection{Odd functions as cocycles}

We now show that the function defined as in \eqref{eq: f_oddness} is either 0-odd or 1-odd or a sum of an 0-odd and 1-odd function. We first simplify the reasoning by considering a single pair of intervals. Let $\phi,\widehat X,\widehat I$ be as above, and $J,J'=\mathfrak I(J)\subset \widehat X$ be intervals and let 
\[
f(x)=\#\{\text{intersections of }\mathcal O(x)\text{ with }J\}-
\#\{\text{intersections of }\mathcal O(x)\text{ with }J'\}.
\]
We have the following result.
\begin{lemma}\label{lem: oddcocycle}
    If $J\cup J'\subseteq \widehat I$, then $f$ is $0$-odd. If $J$ intersects $\widehat I$ in at most finitely many points, then $f$ is $1$-odd. Otherwise, the function $f$ is a sum of a $0$-odd and $1$-odd function.
\end{lemma}
\begin{proof}[Proof of~\Cref{lem: oddcocycle}]
    In the case where $J\cup J'\subseteq \widehat I$, note first that if $\mathcal I:\widehat I\to \widehat I$ is an involution by a rotation by $\pi$, then $J'=\mathcal I(J)$ and $J'\setminus J=\mathcal I(J\setminus J')$. Then $f$ is given by the following formula
    \[
    f(x)=\begin{cases}
        1 & \text{if }x\in J\setminus J';\\
        -1 & \text{if }x\in J'\setminus J;\\
        0 & \text{otherwise,}
    \end{cases}
    \]
and it is clearly $0$-odd.

Assume now that $J$ intersects $\widehat I$ in at most finitely many points. Denote by $\mathfrak I:\widehat X\to \widehat X$ the involution, which is a rotation of $\widehat X$ by $\pi$. Then, since $J'$ is an image of $J$ via $\mathfrak I$ and $\widehat I$ is $\mathfrak I$-invariant, $J'$ also intersects $\widehat I$ in at most finitely many points (the same amount as $J$). More precisely, since $\phi_t=\mathfrak I\circ \phi_{-t}\circ\mathfrak I$ and $\mathcal I=\mathfrak I|_{\widehat I}$, then $\phi_{t_0}(x_0)\in J$ for some $x_0\in \widehat I$ and $t_0\in\R$ iff $\phi_{-t_0}(\mathcal I(x_0))\in J'$.  Thus, if $\tilde{ \mathcal{O}}(x)=\bigcup_{t\in[-\tilde r(x),0)}\phi_t(x)$, where $\tilde r(x)$ is the first return time to $\widehat I$ via $\phi^{-1}$, we get that 
\begin{equation}\label{eq: inters_pt1}
\#\{\text{intersections of }\mathcal O(x)\text{ with }J\}=\#\{\text{intersections of }\tilde{\mathcal O}(\mathcal I(x))\text{ with }J'\}
\end{equation}
and
\begin{equation}\label{eq: inters_pt2}
\#\{\text{intersections of }\mathcal O(x)\text{ with }J'\}=\#\{\text{intersections of }\tilde{\mathcal O}(\mathcal I(x))\text{ with }J\},
\end{equation}
as long as $x$ does not belong to $J$ or $J'$.
However, \Cref{lm:symmetric:flow} ensures that the first return map $\widehat T:\widehat I\to \widehat I$ of the flow is an $\mathcal I$-symmetric IET, so
\[
\phi_{-\tilde r(x)}(\mathcal I(x))=T^{-1}\circ \mathcal I(x)
\]
and hence
\[
\tilde{\mathcal O}(\mathcal I(x))=\mathcal O(T^{-1}\circ \mathcal I(x)).
\]
Then, by \eqref{eq: inters_pt1} and \eqref{eq: inters_pt2}, we get that $f$ is $1$-odd.

It remains to notice that the only missing case is when $J$ is in the direction of $I$ and intersects both $\widehat I$ and $\widehat I^c$ non-trivially. Then we consider splitting $J=J_1\cup J_2$, where $J_1:=J\cap I$ and $J_2=J\cap I^c$. Then $J_2$ is an interval with no intersections with $\widehat I$, while $J_1$ is either one or two interval included in $I$ (the latter case is possible only if $I$ is a part of closed loop in $X$). Since the sum of two $0$-odd functions is $0$-odd, the final assertion of the lemma follows.
\end{proof}
\begin{corollary}\label{cor: sumisalsoodd}
    Let $F$ be as in \eqref{eq: defcocycle}. Then $F$ is a sum of 0-odd and 1-odd function. If additionally all intervals $J_1,\ldots, J_k$ intersect $\widehat I$ in finitely many points, then $F$ is 1-odd.
\end{corollary}
\begin{proof}[Proof of~\Cref{cor: sumisalsoodd}]
    The result follows directly by applying~\Cref{lem: oddcocycle} to each of the functions $f_1,\ldots,f_k$ separately and using the fact that the sum of two 0-odd or 1-odd functions is 0-odd or 1-odd, respectively.
\end{proof}
\begin{remark}
    By~\Cref{cor: sumisalsoodd}, for typical choice of the intervals $J_1,\ldots, J_k$, the function $F$ is $1$-odd. However, it is worth to mention that one can consider also the intervals which yield "typical" $0$-odd functions, i.e. their endpoints are generic in $\widehat I$, with respect to the 1-dimensional Lebesgue measure on $\widehat I$. 
\end{remark}

\section{Large towers}\label{sec:towers}
\label{sec:large}
Throughout this section, we fix a suitable generalized permutation $\pi \in \mathcal D$ (see~\Cref{def:suitable}) and we consider the lift $\widehat \pi$ of $\pi$ (see~\Cref{def:non-canonical}).

We now show that for a generic (for the Masur--Veech measure) flat surface $X(\pi,\lambda,\tau)$ with $(\pi,\lambda,\tau)\in\mathcal S(\mathcal D)$, we can find a sequence of  towers $(\Xi_n\cup \Xi_n')_{n\in\N}$ in $\widehat I$ together with a partial rigidity sequence $(q_n)_{n\in N}$ such that the image of the base of $\Xi_n$ via $\mathcal I$ is very close to the base of $\Xi_n'$ (and vice-versa). For this purpose we use ergodicity of the Rauzy--Veech induction for the quadratic differentials, that is~\Cref{thm:ergodicity}.

\subsection{Construction of the sequences of towers} We first provide a description of the tower picture used in the proof of Theorem \ref{thm: main}
\begin{lemma}\label{lem: towerconstruction}
For every $\varepsilon>0$ and almost every linear involution $S=(\pi,\lambda,\tau)\in\mathcal S(\mathcal D)$, the associated lift $T=(\widehat \pi,\widehat \lambda)$ of $S$, defined on $\widehat I=I\cup I'$, satisfies the following property. There exists an infinite sequence of {quadruples} of disjoint intervals $(I_n,I_n',J_n,J_n')_{n\in\N}$, whose lengths shrink to 0 with $n\to \infty$, such that
    \begin{enumerate}
    \item\label{it: include} $I_n,I_n'\subset I$ and $J_n,J_n'\subset I'$,
    \item\label{it: invclose} $\max \{Leb(I_n\triangle \mathcal I(J_n')),Leb(I_n'\triangle \mathcal I(J_n))\}\le \varepsilon\cdot\min\{Leb(I_n),Leb(I_n'),Leb(J_n),Leb(J_n')\}$,
    \item\label{it: roktower} there exist increasing sequences $(h_n)_{n\in\N}$ and $(h_n')_{n\in\N}$ such that the sets $\bigsqcup_{i=0}^{h_n-1}T^i (I_n)$, $\bigsqcup_{i=0}^{h_n-1}T^i (I_n')$, $\bigsqcup_{i=0}^{h_n'-1}T^i (J_n)$ and $\bigsqcup_{i=0}^{h_n'-1} T^i (J_n')$ are Rokhlin towers of intervals,
    \item\label{it: jumptoothercopy} $T^{h_n}(I_n),T^{h_n}(I_n')\subset I'$, $T^{h_n'}(J_n),T^{h_n'}(J_n')\subset I$ and all these sets are intervals,
    \item\label{it: rigidity} $\max\{Leb(I_n\triangle T^{h_n'}(J_n),\,Leb(I_n'\triangle T^{h_n'}(J_n'),Leb(J_n\triangle T^{h_n}(I_n),\,Leb(J_n'\triangle T^{h_n}(I_n')\}\\ \qquad\le \varepsilon\cdot\min\{Leb(I_n),Leb(I_n'),Leb(J_n),Leb(J_n')\}$,
    \item\label{it: largemes} there exists $c>0$ such that for every $n\in\N$ it holds that 
    \[
    \min\left\{Leb\left(\bigsqcup_{i=0}^{h_n-1}T^i I_n\right),Leb\left(\bigsqcup_{i=0}^{h_n-1} T^i (I_n')\right),Leb\left(\bigsqcup_{i=0}^{h_n'-1}T^i J_n\right),Leb\left(\bigsqcup_{i=0}^{h_n'-1} T^i (J_n')\right)\right\}>c.
    \]
    \end{enumerate}
\end{lemma}
\begin{proof}[Proof of~\Cref{lem: towerconstruction}]
    We will obtain all above properties by choosing an appropriate set of recurrence for the Rauzy-Veech induction $\mathcal R$ on quadratic differentials. Fix a suitable generalized permutation 
\[
\pi=\left( {\pi(1)\ \ldots\ \pi(m)}\atop{\pi(m+1)\ \ldots\ \pi(2d)} \right)
\]
and let $X=X(\pi,\lambda,\tau)$ be a flat surface, with $\lambda \in F_\pi$ generic with respect to $\mathcal R$. Let $\widehat X$ be a double {orientating} covering of $X$ and let $\widehat T=(\widehat \pi,\hat\lambda)$ be the first return map of the vertical flow $\phi$ to $\widehat I=I\cup I'$ (see Section \ref{sec:lift:involution} for notations). 
Since $\pi$ is suitable, there exists a suitable pair of symbols  $\alpha,\beta\in\A$,  such that there are four distinct numbers $i,i'\in\{1,\ldots,m\}$ and $j,j'\in\{m+1,\ldots,2d\}$ for which
\begin{equation}\label{eq: alphabetaposition}
\pi(i)=\pi(i')=\alpha\quad\text{and}\quad \pi(j)=\pi(j')=\beta.
\end{equation}
We denote the second (counting from the left) copy of $\alpha$ in $\widehat\pi$ by $\alpha'$ and the second copy of $\beta$ by $\beta'$.

Fix $\varepsilon>0$ and consider a set $\mathcal C:=\mathcal C(\varepsilon)\subset\mathcal S(\mathcal D)$ such that $(\pi,\lambda,\tau)\in \mathcal C$ iff there exists a constant $\delta>0$, which depends only on $\mathcal C$ such that
\begin{enumerate}
    \item[$\mathfrak A$.]\label{it: widetower}  $\min{\lambda_{\alpha},\lambda_{\beta}}>\frac{1}{2}-\frac{\varepsilon}{4}$
    \item[$\mathfrak B$.]\label{it: largemes_pf} $\min_{\gamma\in \hat\A}\hat h_{\gamma} >\delta$.
\end{enumerate}
Note that this is an open subset of $\mathcal S(\mathcal D)$. Hence to ensure that it is of positive measure, it is enough to show that with some $\delta>0$ it is non-empty. For this purpose take any half-translation surface with $X^0=(\pi,\lambda^0,\tau^0)$ such that $\min\{\lambda^0_{\alpha},\lambda^0_{\beta}\}>\frac{1}{2}-\frac\varepsilon 4$ and take $\mathcal C$ as a neighborhood of $X^0$ small enough, so that Property \eqref{it: largemes_pf} is satisfied for some $\delta>0$. To see that such $X^0$ exists, it suffices to take any half translation surface with combinatorial data $\pi$, add $\tfrac{4}{\varepsilon}$ to $\lambda_{\alpha}$ and $\lambda_{\beta}$ and renormalize the newly obtained length vector, all without changing the {vector $\tau$, and so without changing $h$ as well} (see Figure \ref{fig:stretching}.
    \begin{figure}
        \centering
        \includegraphics[width=0.95\linewidth]{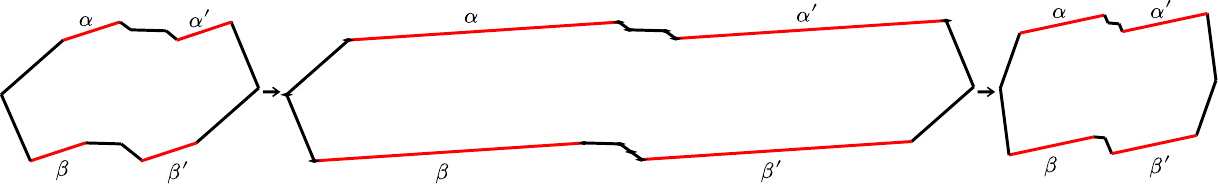}
        \caption{To get desired length vector without modifying $\tau$, we stretch horizontally the sides of the polygon corresponding to $\alpha,\alpha',\beta$ and $\beta'$, then we normalize everything horizontally, keeping the proportions between the intervals.}
        \label{fig:stretching}
    \end{figure}

It remains to check, whether the choice of the set $\mathcal C$ guarantees that Conditions \eqref{it: include}-\eqref{it: largemes} are satisfied. By ergodicity of the (normalized) Rauzy-Veech induction $\mathcal R$ on the space of quadratic differentials (see~\Cref{thm:ergodicity}), for a generic $(\pi,\lambda,\tau)\in \mathcal S(\mathcal D)$, there exists an increasing sequence $(k_n)_{n\in\N}$ such that $\mathcal R^{k_n}(\pi,\lambda,\tau)\in\mathcal C$. Let $\widehat I^{(n)}=I^{(n)}\cup {I'}^{(n)}$ be the induced domain obtained in the $k_n$-th step of the induction and let $\widehat I^{(n)}_{\gamma}$, where $\gamma\in \hat\A$, be the intervals exchanged by the map $\widehat T_n$, which is $\widehat T$ induced to $\widehat I^{(n)}$. For every $n\in\N$, we now take
\[
I_n:=\widehat I^{(n)}_{\alpha},\quad I_n':=\widehat I^{(n)}_{\alpha'},\quad J_n:=\widehat I^{(n)}_{\beta},\quad \text{and}\quad J_n':=\widehat I^{(n)}_{\beta'}.
\]
 Moreover, we take $h_n:=\hat h^{(n)}_{\alpha}$ to be the height of the Rokhlin tower over $I_n$ obtained by the Rauzy-Veech induction, while $h_n':=\hat h^{(n)}_{\beta}$ is the height of the tower over $I_n'$.  Since $|I^{(n)}|\to 0$ as $n\to \infty$, we have $\lim_{n\to\infty}\max\{|I_n|,|I_n'|,|J_n|,|J_n'|\}=0$. 

We now verify, that with such choice of $(I_n)_{n\in\N}$, $(I_n')_{n\in\N}$, $(J_n)_{n\in\N}$, and $(J_n')_{n\in\N}$ the assertions of the lemma are satisfied. First note that \eqref{it: include} follows directly from the choice of $\alpha$ and $\beta$. { Now we show that the first return time of the points from the interval $I_n'$ is equal $h_n$ (the proof that the first return time of points from the interval $J_n'$ is equal $h_n'$ is done symmetrically). Let $\tilde h_n$ be the height of the tower over $I_n'$ (so the first return time of points from $I_n'$ to $\widehat I^{(n)}$) and assume first that $\tilde h_n>h_n$. By $\mathfrak A$, there exists a point $z\in I_n'$ such that $T^{\tilde h_n}(z)\in \mathcal I(I_n)$ and so $\mathcal I\circ T^{\tilde h_n}(z)\in I_n$. Thus $h_n$ is the first return time of $\mathcal I\circ T^{\tilde h_n}(z)$ to $\widehat I^{(n)}$. We conclude
\[
T^{h_n}\circ \mathcal I\circ T^{\tilde h_n}(z)=\mathcal I\circ T^{\tilde h_n-h_n}(z)\in \widehat I^{(n)}\ \Rightarrow\ T^{\tilde h_n-h_n}(z)\in \widehat I^{(n)},
\]
which contradicts the fact that $\tilde h_n$ was the first return time of $z$ to $\widehat I^{(n)}$. To get a contradiction in the case $\tilde h_n<h_n$, it suffices to take $z\in I_n$ such that $T^{h_n}(z)\in \mathcal I(I_n')$ and proceed analogously.}

Now, Conditions  \eqref{it: roktower} and \eqref{it: jumptoothercopy} follow easily by the choice of $\alpha$, $\beta$ and the fact that  Rauzy-Veech algorithm yields decomposition of the interval $\widehat I$ into Rokhlin towers of intervals.{ Since, again by the choice of $\alpha$, $\beta$ and also by the fact that $\widetilde \pi$ does not swap the order of $\alpha$ and $\alpha'$ as well as $\beta$ and $\beta'$, we have $\mathcal I(I_n),T^{h_n}(I_n),\mathcal I(I_n'),T^{h_n}(I_n')\in {I'}^{(n)}$ and $\mathcal I(J_n),T^{h_n'}(J_n),\mathcal I(J_n'),T^{h_n'}(J_n')\in {I'}^{(n)}$, the Conditions \eqref{it: invclose} and \eqref{it: rigidity} follow from $\mathfrak A$.}

By $\mathfrak B$, {the zippered rectangles} obtained in the $k_n$-th step of the (non-normalized) Rauzy-Veech induction are of height at least $\tfrac{\delta}{|\widehat I^{(n)}|}$. Thus, the tower $\bigsqcup_{i=0}^{h_n-1}T^i I_n$, which is fully contained in the zippered rectangle over $\widehat I^{(n)}_{\alpha}$, has the height $h_n$ not smaller than $\tfrac{\delta}{\xi|\widehat I^{(n)}|}$, where $\xi:=\max_{\gamma\in\widehat \A}\hat h_{\gamma}$. The same estimates hold for the tower $\bigsqcup_{i=0}^{h_n'-1} T^i (I_n')$. {Then by $\mathfrak A$, Condition~\ref{it: largemes} holds for $c:=\xi\cdot\delta\cdot (\frac{1}{2}-\tfrac{\varepsilon}{4})$. By performing the same reasoning for other towers, we get \eqref{it: largemes} and we finish the proof.}
\end{proof}

{
\subsection{Symmetric crossings}
Among the four towers constructed in~\Cref{lem: towerconstruction}, two couples can be paired to obtain two large "cylinders" filling a very large part of the surface $\widehat X$. In the proof of~\Cref{thm: main} as one of the main arguments, we use the fact that the cocycle $F$ is not only \emph{odd} but also (almost) \emph{symmetric}, that is, the values it attains on each of these "cylinders" is very comparable (essentially equal). Intuitively, this comes from the fact that a suitable permutation "traps" the orbits between two large cylinders, forcing these orbits to cross each of them alternately. More precise statement of this fact is the following.
\begin{lemma}\label{eq: equalBS}
    Let $F$ be as in Proposition \ref{prop: cocycleform}. Under the assumption of $\pi$ being suitable, there exists a subsequence of the quadruples of towers constructed  in Lemma \ref{lem: towerconstruction} for $\varepsilon\le 10^{-9}$, such that for $z,z'\in\widehat I$, outside perhaps a measure zero set, satisfying 
    \begin{equation}\label{eq: 4maintowers}
    \mathcal O(z,h_n+h_n')\subset \bigsqcup_{i=0}^{h_n-1}T^i I_n\sqcup \bigsqcup_{i=0}^{h_n'-1}T^i J_n\quad\text{and}\quad\mathcal O(z',h_n+h_n')\subset \bigsqcup_{i=0}^{h_n-1}T^i I_n'\sqcup \bigsqcup_{i=0}^{h_n'-1}T^i J_n',
    \end{equation}
    we have for $n$ large enough
    \begin{equation}\label{eq: the same BS}
    \left|S_{h_n+h_n'}(F)(z)-S_{h_n+h_n'}(F)(z')\right|\le 4k,
    \end{equation}
    where $k$ is the number of slits in $X$.
    
\end{lemma}
\begin{proof}[Proof of~\Cref{eq: equalBS}]
    Recall that $F$ is a sum of is a sum of functions $f_j$ as in \eqref{eq: f_oddness}. Let us fix the slit $J_j$ (analogous computation works for $J_j'$) and investigate the Birkhoff sums of the function $g:\widehat I\to \N$, where 
    \[
    g(x)=\#\{\text{intersections of $\mathcal O(x)$ with $J_j$}\}.
    \]
    Then 
    \[
    S_{h_n+h_n'}(g)(x)=\sum_{j=0}^{h_n+h_n'-1}\#\{\text{intersections of $\mathcal O(T^j x)$ with $J_j$}\}.
    \]
    For any $x$ satisfying the assumptions of the lemma, denote by 
    \[
    \tilde{\mathcal O}(x):=\bigcup_{j=0}^{h_n+h_n'-1}\mathcal O(T^j(x))=\bigcup_{t\in[0,\sum_{j=0}^{h_n+h_n'-1}r(T^jx))}\phi_t(x)
    \]
    the orbit obtained by considering the first return of $x$ to the floor of one of the towers in \eqref{eq: 4maintowers}. 

    From now on, we consider only points not in the slit $J_j$. Take two points $z,z'\in \widehat I$, which satisfy \eqref{eq: 4maintowers}. We claim that $J_j$ intersects $\tilde{\mathcal O}(z)$ and $\tilde{\mathcal O}(z')$ alternately. Then, by taking into account the endpoints of $J_j$, we get
    \[
    \left|S_{h_n+h_n'}(g)(z)-S_{h_n+h_n'}(g)(z')\right|\le 2.
    \]
    By summing up over slits, we get \eqref{eq: the same BS}.

    \begin{figure}
        \centering
        \includegraphics[width=0.8\linewidth]{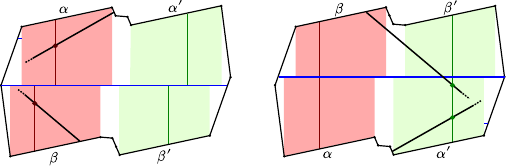}
        \caption{Illustration of the proof of Lemma \ref{eq: equalBS} with two pieces of slits. The slits crossing the orbit in the red cylinder, after leaving, has to cross the orbit in the green cylinder.}
        \label{fig:slitscrossing}
    \end{figure}

    It remains to prove that $J_j$ intersects $\tilde{\mathcal O}(z)$ and $\tilde{\mathcal O}(z')$ alternately. Since both $z$ and $z'$ are not on the slit, we consider $n\in\N$ large enough so that 
    \begin{equation}\label{eq: nodoubleintersections}
        \min\{\operatorname{dist}(z,J_j),\operatorname{dist}(z',J_j)\}\ge \min\{1,\ell\}\cdot\varepsilon\cdot(|I^{(n)}|+|I'^{(n)}|),
    \end{equation}
    where $\ell$ is the slope of $J_j$.
Note that in view of \eqref{eq: nodoubleintersections}, the slit $J_j$, seen as an orbit of the translation flow, crosses $\tilde{\mathcal O}(z)$ exactly once before leaving $\bigsqcup_{i=0}^{h_n-1}T^i I_n\sqcup \bigsqcup_{i=0}^{h_n'-1}T^i J_n$ and it crosses  $\tilde{\mathcal O}(z')$ exactly once before leaving $\bigsqcup_{i=0}^{h_n-1}T^i I_n'\sqcup \bigsqcup_{i=0}^{h_n'-1}T^i J_n'$.

Let $(\alpha,\beta)$ be the suitable pair of symbols from the proof of Lemma \ref{lem: towerconstruction} and let $i,i',j,j'$ be the symbols defined in \eqref{eq: alphabetaposition}. Then for any $\hat\gamma\in\hat \A$ being a lift of $\gamma\in\A$ satisfying
\begin{equation}\label{eq: inbetweensymbols}
    i<\pi(\gamma)<i'\quad\text{or}\quad j<\pi(\gamma)<j',
\end{equation}
for every $n\in\N$ the Rokhlin tower $\bigsqcup_{i=0}^{\hat h_{\gamma}^{(n)}-1}T^i(\widehat I_{\hat\gamma}^{(n)})$ borders only the towers $\bigsqcup_{i=0}^{\hat h_{\delta}^{(n)}-1}T^i(\widehat I_{\hat\delta}^{(n)})$, with $\delta$ either satisfying \eqref{eq: inbetweensymbols} or $\delta\in\{\alpha,\alpha',\beta,\beta'\}$. Thus, if for simplicity we assume that $J_j$ is parametrized with a positive partial derivative along the $x$-coordinate, then $J_j$ after leaving the set $\bigsqcup_{i=0}^{h_n-1}T^i I_n\sqcup \bigsqcup_{i=0}^{h_n'-1}T^i J_n$ it goes through some rectangles corresponding to symbols satisfying \eqref{eq: inbetweensymbols} and enters $\bigsqcup_{i=0}^{h_n-1}T^i I_n'\sqcup \bigsqcup_{i=0}^{h_n'-1}T^i J_n'$ (see Figure \ref{fig:slitscrossing}). Symmetrically, by moving against the parametrization, we get that it cannot enter $\bigsqcup_{i=0}^{h_n-1}T^i I_n'\sqcup \bigsqcup_{i=0}^{h_n'-1}T^i J_n'$ without entering $\bigsqcup_{i=0}^{h_n-1}T^i I_n\sqcup \bigsqcup_{i=0}^{h_n'-1}T^i J_n$ first. This finishes the proof of~\Cref{eq: equalBS}.
\end{proof}

\begin{remark}\label{rem: doublepole}
    Note that if the suitable pair $(\alpha,\beta)$ is such that if $i,i',j,j'$ are as in \eqref{eq: alphabetaposition} and satisfy $i'-i=j'-j=1$ (i.e. we have two simple poles), then the proof of Lemma \ref{eq: equalBS} trivializes, since then the sets $\bigsqcup_{i=0}^{h_n-1}T^i I_n\sqcup \bigsqcup_{i=0}^{h_n-1}T^i I_n'$ and $\bigsqcup_{i=0}^{h_n'-1}T^i J_n\sqcup \bigsqcup_{i=0}^{h_n'-1}T^i J_n'$ become single towers of intervals over $I_n\sqcup I_n'$ and $J_n\sqcup J_n'$ (which become single intervals). 
\end{remark}

}

\section{Proof of Theorem \ref{thm: main}}\label{sec:proof}

We are now ready to prove the main result of this paper. Let us fix $\cQ(\underline{\kappa})$ a suitable stratum  of quadratic differentials. By~\Cref{thm:suitable}, any surface in $\cQ(\underline{\kappa})$ can be represented as $X(\pi,\lambda,\tau)$ where $\pi$ is a suitable permutation. Thus we can apply results from~\Cref{sec:large}.

For clarity, we present the proof under the hypothesis of Remark \ref{rem: doublepole}. 
The general case goes along the same steps, thanks to Lemma \ref{eq: equalBS}. The main step is choosing the set of allowed discontinuities of function $F$, defined as in Section \ref{sec: oddfunctions} so that they all lie in the interior of a subsequence of towers constructed in the previous section. Moreover, we will demand that these discontinuities are not vertically aligned inside the aforementioned towers. Then we prove that the ``jumps'', i.e. the differences of values of $F$ on both sides of each of the discontinuity are essential values of $T_F$ and actually $Ess(T_F)=G$, which concludes the proof by~\Cref{thm: essval}. 

We begin from remarking that the typical choice of discontinuities of $F$ is coherent with the typical choice of the intervals $J_1,\ldots,J_k$. Indeed, function $F$ has a discontinuity at point $x\in \widehat I$ if one of the intervals $J_j$ or $J_j'$, $j=1,\ldots,k$, has an endpoint in the forward orbit of segment $\mathcal O(x)$. It remains to notice that the union of the sets $\mathcal O(x)$ forms a full measure set in $\widehat X$ if the union is taken over $x$ coming from a subset of full Lebesgue measure of $\widehat I$. Hence, from now on we focus solely on the skew product $T_F$ and the properties of the IET $T$ and the cocycle $F$. For every $1\le j\le k$, we denote by $u_j$ and $v_j$ the discontinuities of $F$ coming from being in the pre-image of endpoints of $J_j$ and analogously, $u_j'$ and $v_j'$ for the discontinuities of $F$ coming from $J_j'$. 

\begin{remark}
 In general, the function $F$ can have more discontinuities than those coming from the endpoints of the intervals $J_j$ and $J_j'$. Namely, if the intervals $I$ and $I'$ intersect $J_j$ or $J_j'$ for some $j\in\{1,\ldots,k\}$, then the points of intersection may also become discontinuities of $F$. However, by applying the Rauzy--Veech induction to $T$, we may assume that the intervals $I$ and $I'$ do not intersect any of the intervals $J_j$ or $J_j'$.
\end{remark}

\subsection{The choice of partial rigidity sequence.} We will assume from now on w.l.o.g that $Leb(\widehat I)=1$.  Let $k>0$ and let $T$ be an IET that satisfies the conclusion of~\Cref{lem: towerconstruction} for $\varepsilon:=(256\cdot k)^{-1}$ and for every $n\in\N$, let $I_n,I_n',h_n, h_n'$ and $c$ be given by this lemma. To prove~\Cref{thm: main}, we make use of~\Cref{prop:intessentialvalue}. More precisely, for each $1\le j \le k$, we will find a sequence of partial rigidity sets $(\Xi_n^{ j })_{n\in\N}$ and a sequence of partial rigidity times $(q_n^{ j })_{n\in\N}$ which satisfy the assumptions of Proposition \ref{prop:intessentialvalue} for $-g_ j $. Note that $G=\langle -g_1,\ldots, -g_k \rangle$ and thus, by Theorem \ref{thm: essval}, our strategy yields ergodicity of the considered skew products. 

For each $1\le j  \le k$, the set $(\Xi_n^{ j })_{n\in\N}$ is chosen as a subtower of $\bigsqcup_{i=0}^{h_n-1}T^i I_n$. Moreover, for every $1\le j  \le k$ we choose $q_n^{ j }=h_n+h_n'$, independent of $ j $. For every $n\in\N$, let $c_n$ be the midpoint of $I_n$, $a_n:=c_n-\tfrac{1}{4}|I_n|$, $b_n:=c_n+\tfrac{1}{4}|I_n|$ and consider a subinterval $E_n:=(a_n,b_n)\subset I_n$ and a set $\Xi_n:=\bigsqcup_{i=0}^{h_n-1} T^{i}(E_n)$. We now show the following lemma.
\begin{figure}
\includegraphics[scale=0.9]{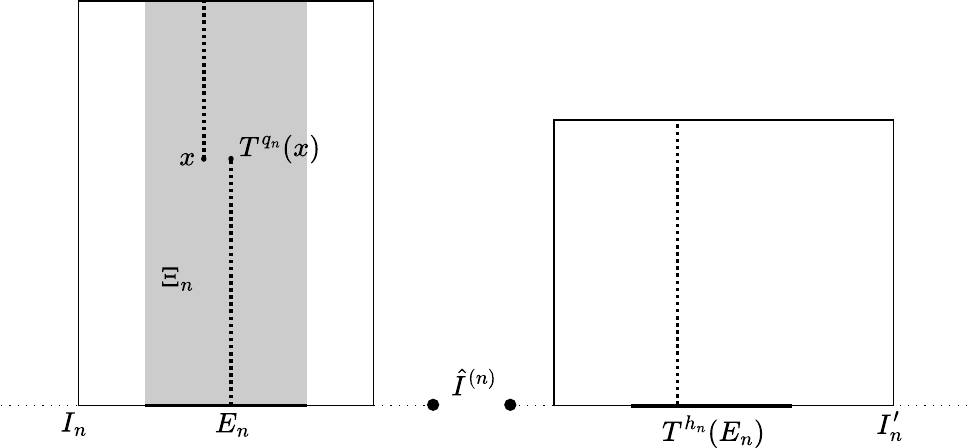}\caption{The choice of partial rigidity tower $\Xi_n$ (shaded) with an exemplary rigid orbit.}
\end{figure}
\begin{lemma}\label{lem: choiceofpartrig}
The sequence $(q_n)_{n\in\N}$ is a partial rigidity sequence for $T$ along $(\Xi_n)_{n\in\N}$. More precisely, for every $n\in\N$, $T^{q_n}$ acts on $\Xi_n$ via translation by at most ${\varepsilon}{|I_n|}$.
\end{lemma}
\begin{proof}[Proof of~\Cref{lem: choiceofpartrig}]
    The Condition (i) in~\Cref{def:rigidity} of partial rigidity follows directly from Condition \ref{it: largemes} in Lemma \ref{lem: towerconstruction}, while the Condition (ii) follows from the fact that the sequence $\{\Xi_n\}_{n\in\N}$ is a sequence of Rokhlin towers with bases ${E_n}$, shrinking in measure to 0. 
    
    To show condition (iii) holds, first note that in view of Condition \ref{it: jumptoothercopy} and Condition \ref{it: rigidity} from Lemma \ref{lem: towerconstruction} and the choice of $E_n$, for every $n\in\N$ we have
    \[
    T^{h_n}(E_n)\subset I_n'\quad \text{and, by definition,}\quad T^{q_n}(E_n)=T^{h_n'}\left(T^{h_n} E_n \right).
    \]
    More precisely, for every $x\in E_n$ we have 
    \[
    |T^{{q_n}}(x)-x|\le \varepsilon\cdot \min\{|I_n|,|I_n'|\}\le {\varepsilon}{I_n}.
    \]
    Since for every $j\in\{0,\ldots,h_n-1\}$, $T$ acts on $T^jI_n$ via translation, this finishes the proof of the lemma.
\end{proof}
It is easy to see that if $(h_n)_{n\in\N}$ is a partial rigidity sequence along  $\{\Xi_n\}_{n\in\N}$, it is also a partial rigidity sequence along any sequence of towers $\{\tilde \Xi_n\}_{n\in\N}$ with $\tilde \Xi_n\subseteq \Xi_n$. Since, as we already mentioned, we will choose the towers $\Xi_n^{ j }$ to be subtowers of $\Xi_n$, we have that the partial rigidity assumption in~\Cref{prop:intessentialvalue} is satisfied. 

\subsection{Discontinuity points.} For every $n\in\N$, $E_n=(a_n,b_n)$ is a base of the tower $\Xi_n$ (see the previous subsection). Let 
\[
\mathcal E_{n,s}:=(a_n+s\tfrac{|E_n|}{16k},a_n+(s+1)\tfrac{|E_n|}{16k})\subset E_n\quad\text{for}\quad s=0,\ldots,4k-1.
\]
For $1\le  j \le k$, consider the towers 
\[
U_n^{ j }:=\bigsqcup_{i=0}^{h_n-1} T^i(\mathcal E_{n,4 j -1})\quad\text{and}\quad V_n^{ j }:=\bigsqcup_{i=0}^{h_n-1} T^i(\mathcal E_{n,4 j -4}).
\]
We will impose the discontinuities of $F$ to belong inside the above towers. For this purpose, 
let us recall the classical result by King.
\begin{lemma}[\cite{king_joining-rank_1988}, Lemma 3.4 and remark p. 203]
    Let $T$ be a probability preserving ergodic system of a probability standard Borel space $(X,\mathcal B,\mu)$ and let $X_n$ be a sequence of Rokhlin towers such that there exists $\delta>0$ for which $\inf_{n\in\N}\mu(X_n)>\delta$ and $\lim_{n\to\infty}\mu(X_n\triangle TX_n)=0$. Then for $\mu$-almost every $x\in X$, there exists an increasing sequence $(n_k)_{k\in\N}$ of natural numbers such that for every $k\in\N$, we have $x\in X_{n_k}$.
\end{lemma}

By the above lemma, passing to a subsequence if necessary, we may assume that $u_j\in U_n^j$ and $v_j\in V_n^j$ for every $1\le j\le k$ and $n\in\N$. We know that the discontinuities of $F$ which come from the intervals $J_j$ are separated. We will now show  that the discontinuities that come from $J_j'$, the points $u_j'$ and $v_j'$ are separated from all the points $u_j$ and $v_j$.
\begin{lemma}\label{lem: reflecteddiscs}
For every $1\le j\le k$, we have $u_j',v_j'\notin \bigsqcup_{i=0}^{h_n-1}(a_n,a_n+\tfrac{2}{3}|E_n|)$.
\end{lemma}
\begin{proof}[Proof of~\Cref{lem: reflecteddiscs}]
    Let $1\le j\le k$. The point $v_j$ seen on $\widehat X$ is equal to $\phi_{-r_j}(z_j)$, where $z_j$ is one of the endpoints of $J_j$ and $r_j>0$. Then $\mathcal I(z_j)$ is an endpoint of $J_j'$ and  $T(v_j')=\phi_{r_j}(\mathfrak I (z_j))=\mathfrak I(\phi_{-r_j}(z_j))=\mathcal I(v_j)$ (up to renaming $v_j'$ and $u_j'$). Thus 
    \begin{equation}\label{eq: relationvjvj'}
v_j'=T^{-1}\circ \mathcal I(v_j).
    \end{equation}

    Let $m_n$ be such that $v_j\in T^{m_n}(\mathcal E_{n,4j-4})$. By \eqref{eq: relationvjvj'} we have 
    \[
    T^{m_n}(v_j')=T^{-1}\circ \mathcal I\circ T^{-m_n}(v_j).
    \]
    By the choice of $E_n$ and Condition \ref{it: invclose} in Lemma \ref{lem: towerconstruction}, we have $\mathcal I\circ T^{-m_n}(v_j)\in I_n'$ and if $c_n'$ is the midpoint of $I_n'$ then
\[
\mathcal I\circ T^{-m_n}(v_j)\in (c_n'+{(\tfrac{1}{8}-\varepsilon)|I_n'|},c_n'+{(\tfrac{1}{4}+\varepsilon)|I_n'|})
\]
and by Condition \ref{it: largemes} in Lemma \ref{lem: towerconstruction}, we have
\[
T^{-h_n}(c_n'+{(\tfrac{1}{8}-\varepsilon)|I_n'|},c_n'+{(\tfrac{1}{4}+\varepsilon)|I_n'|})\subset (c_n+{(\tfrac{1}{8}-3\varepsilon)|I_n|},c_n'+{(\tfrac{1}{4}+3\varepsilon)|I_n|})
\]
and thus
\[
v_j'\in T^{h_n-m_n-1}(c_n+{(\tfrac{1}{8}-3\varepsilon)|I_n|},c_n'+{(\tfrac{1}{4}+3\varepsilon)|I_n|}).
\]
By the choice of $\varepsilon$, this yields the result.
\end{proof}

\subsection{The essential values of $T_F$} 
We are now ready to conclude the proof of Theorem \ref{thm: main}. 

We first establish  $S_{q_n}(F)\left(T^{-q_n}(c_n)\right)=0$. Then we will compare the orbit of an element $x\in \Xi_n^{j}$ in a sub-tower of $\Xi_n$ with the orbit of $c_n$ to show that $S_{q_n}(F)(x) = -g_j$, namely the generator $g_j$ is an essential value of $F$.

\subsubsection{The orbit of $c_n$} We will show that $S_{q_n}(F)\left(T^{-q_n}(c_n)\right)=0$.

By passing to a subsequence if necessary, we may assume that the value of the translation by which $T^{q_n}$ acts on $\Xi_n$ is of constant sign. If this value is positive then for every $j\in\{1,\ldots,k\}$, we set
\[
\Xi_n^{j}:=\bigsqcup_{i=0}^{h_n-1}T^{i}(\mathcal E_{n,4j-3})
\]
and, otherwise if it is negative we set
\[
\Xi_n^{j}:=\bigsqcup_{i=0}^{h_n-1}T^{i}(\mathcal E_{n,4j-2}).
\]
Note that in both cases $Leb(\Xi_n^{j})>\tfrac{c}{32k}$, which together with Lemma \ref{lem: choiceofpartrig} gives that $(h_n)_{n\in\N}$ is a partial rigidity sequence along $(\Xi_n^j)_{n\in\N}$ for every $1\le j\le k$. The rest of the proof in both cases is symmetric, so we assume that $T^{q_n}$ acts on $\Xi_n$ via translation by a positive number for every $n\in\N$. 

\begin{figure}
\includegraphics[scale=0.81]{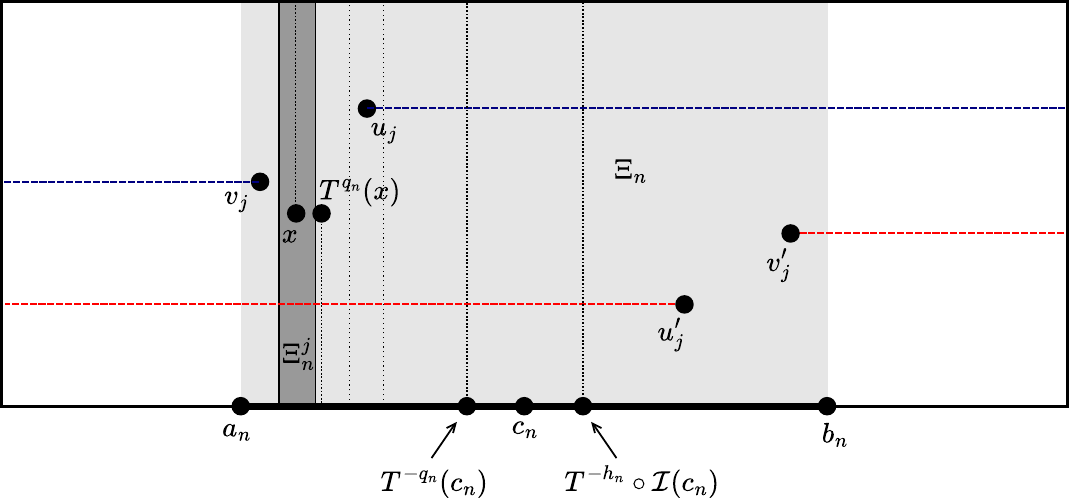}\caption{The illustration of the tower $\Xi_n^{j}\subset \Xi_n$. The orbit of $x$ crosses the interval (or union of intervals) corresponding to $J_j$ (blue) one time less than the orbit of $T^{-q_n}(c_n)$ and the same number of times the interval corresponding to $J_j'$ (red). }
\end{figure}

Let us recall that for every $n\in\N$ we denote by $c_n$ the midpoint of $I_n$, which by definition of $E_n$, is also the midpoint of $E_n$.  Since, by Lemma \ref{lem: choiceofpartrig}, the map $T^{q_n}$ acts on $E_n$ via a translation by at most $\varepsilon|I_n|=2\varepsilon|E_n|$, we have that $T^{-q_n}(c_n)\in (a_n+\frac{1}{4}|E_n|,a_n+\frac{2}{3}|E_n|)$ and similarly, by Condition \ref{it: invclose} and \ref{it: rigidity} in Lemma \ref{lem: towerconstruction}, we have that
\begin{equation}\label{eq: pointsofinterest}
\begin{split}
&T^{-1}\circ \mathcal I(c_n)\in T^{h_n-1}(a_n+\tfrac{1}{4}|E_n|,a_n+\tfrac{2}{3}|E_n|)\qquad  \text{and} \\
&T^{-h_n+1}(T^{-1}\circ \mathcal I(c_n)),T^{h_n'+1}(T^{-1}\circ \mathcal I(c_n))\in (a_n+\tfrac{1}{4}|E_n|,a_n+\tfrac{2}{3}|E_n|). 
\end{split}
\end{equation}
By the choice of sets $U_n^j$ and $V_n^j$ as well as by Lemma \ref{lem: reflecteddiscs}, for every $i\in\{0, \ldots, q_n-1\}$, \eqref{eq: pointsofinterest} yields the result that the interval with endpoints at $T^i(T^{-q_n}(c_n))$ and $T^{i}(T^{-h_n}(\mathcal I (c_n))) $ is an interval of continuity of $F$. Thus, since $F$ is piecewise constant, for every $i\in\{0, \ldots, q_n-1\}$ we have
\[
F\left(T^i(T^{-q_n}(c_n))\right)=F\left(T^{i}(T^{-h_n}(\mathcal I (c_n)))\right)
\]
and thus
\begin{equation}\label{eq: BSsame}
S_{q_n}(F)\left(T^{-q_n}(c_n)\right)=S_{q_n}(F)\left(T^{-h_n}(\mathcal I (c_n))\right).
\end{equation}
On the other hand, by Corollary \ref{cor: sumisalsoodd}, the function $F$ is odd. Then 
by~\Cref{eq: oddBS} we get
\begin{equation}\label{eq: BSopposite_partial}
S_{q_n}(F)\left(T^{-q_n}(c_n)\right)=-S_{q_n}(F)\left(T^{-1}\circ \mathcal I(c_n)\right) - 
f(c_n) + f(T^{-q_n}(c_n))
=-S_{q_n}(F)\left(T^{-1}\circ \mathcal I(c_n)\right),
\end{equation}
where the last equality follows from the fact that the interval with the endpoints $c_n$ and $T^{q_n}(c_n)$ is a continuity interval of $F$, which in turn again follows from the fact that $T^{q_n}$ acts on $E_n$ via a translation by at most $\varepsilon|I_n|=2\varepsilon|E_n|$. Moreover, by \eqref{eq: pointsofinterest}, for every $i=0,\ldots, h_n-2$, the interval with endpoints $T^i(T^{-h_n}(\mathcal I (c_n)))$ and $T^i(T^{h_n'+1}(T^{-1}\circ \mathcal I(c_n)))$ is a continuity interval of $F$ and thus
\[
S_{q_n}(F)\left(T^{-1}\circ \mathcal I(c_n)\right)=S_{q_n}(F)\left(T^{-h_n}(\mathcal I (c_n))\right),
\]
which together with \eqref{eq: BSopposite_partial} gives
\begin{equation}\label{eq: BSopposite}
    S_{q_n}(F)\left(T^{-q_n}(c_n)\right)=-S_{q_n}(F)\left(T^{-h_n}(\mathcal I (c_n))\right).
\end{equation}
By considering \eqref{eq: BSsame} and \eqref{eq: BSopposite} together we get
\begin{equation}\label{eq: BSzero}
S_{q_n}(F)\left(T^{-q_n}(c_n)\right)=0,
\end{equation}
which is a crucial stepping stone as the rest of the proof will rely on comparison with this orbit.

\subsubsection{The orbit $x\in \Xi_n^{j}$}
Now fix $1\le j\le k$ and let $x\in \Xi_n^j$. Let $m(x)$ be such that $x\in T^{m}(x)(\mathcal E_{n,4j-3})\subset T^{m(x)}(E_n)$. Note that by the choice of $\varepsilon$, Lemma \ref{lem: choiceofpartrig} and the fact that $T^{q_n}$ acts on $\Xi_n$ via translation by a positive value, we have that 
\begin{equation}\label{eq: orbitawayfromdiscs}
\{T^{i}(x)\}_{i=0}^{q_n-1}\subset \bigsqcup_{i=0}^{q_n-1}T^{i}(\mathcal E_{n,4j-3}\cup \mathcal E_{n,4j-4}).
\end{equation}
By the fact that $F$ is piecewise constant, the points $u_j$ and $v_j$ are positioned inside $U_n^j$ and $V_n^j$ respectively and by Lemma \ref{lem: reflecteddiscs} the discontinuties $u_j'$ and $v_j'$ do not lie between the orbit of $x$ and of $T^{-q_n}(c_n)$, we get that
\[
S_{q_n}(F)(x)=S_{q_n}(F)(x)-S_{q_n}(F)\left(T^{-q_n}(c_n)\right)=\sum_{l\mid 4l-4>4j-2}g_{l}-\sum_{l\mid 4l-1>4j-2}g_l=-g_j.
\]
Since $x\in \Xi_n^j$ is arbitrary, this shows that the sequences $(q_n)_{n\in\N}$ and $(\Xi_n^j)_{n\in\N}$ satisfy the assumptions of Proposition \ref{prop:intessentialvalue} with $a=-g_j$. Thus $g_j\in Ess(T_f)$. Since $j\in\{1,\ldots,k\}$ is also arbitrary, we have that $G=Ess(T_f)$, which by Theorem \ref{thm: essval} gives ergodicity of $T_F$. Hence the associated vertical flow $\Phi$ on the surface $\mathcal X$, constructed as in~\Cref{sec: oddfunctions}, is ergodic and the proof of Theorem \ref{thm: main} is concluded.

\bibliographystyle{alpha}

\bibliography{Bibliography.bib}
\end{document}